\documentclass[11pt]{amsart}
\usepackage[margin=1.0in]{geometry}

\usepackage[T1]{fontenc}
\usepackage[utf8]{inputenc}
\usepackage{lmodern}
\usepackage{comment}
\usepackage{hyperref, amsmath, amssymb, mathtools}
\usepackage{verbatim}
\usepackage{amsthm}
\usepackage{amsfonts}
\usepackage{amsmath}
\usepackage{mathrsfs}  
\usepackage{comment}
\usepackage{chngcntr}
\usepackage{tikz-cd}
\usepackage{ctable}

\newtheorem{thm}{Theorem}
\newtheorem*{thm*}{Theorem}
\newtheorem{lemma}[thm]{Lemma}
\newtheorem{corollary}[thm]{Corollary}

\newtheorem{prop}[thm]{Proposition}
\newtheorem*{prop*}{Proposition}
\theoremstyle{definition}
\newtheorem{example}[thm]{Example}

\newtheorem{defn}{Definition}
\newtheorem{remark}[thm]{Remark}
\numberwithin{thm}{section}
\numberwithin{equation}{section}

\newcommand{\R}{\mathbb{R}}
\newcommand{\Q}{\mathbb{Q}}
\newcommand{\Z}{\mathbb{Z}}
\newcommand{\F}{\mathbb{F}}

\newcommand{\C}{\mathbb{C}}
\newcommand{\A}{\mathbb{A}}

\newcommand{\GL}{\text{GL}}

\newcommand{\calE}{\mathcal{E}}

\newcommand{\Spec}{\text{Spec }}
\newcommand{\calM}{\mathcal{M}}
\newcommand{\calP}{\mathcal{P}}

\newcommand{\calU}{\mathcal{U}}
\newcommand{\calV}{\mathcal{V}}
\newcommand{\calY}{\mathcal{Y}}

\newcommand{\scrP}{\mathscr{P}}

\newcommand{\bP}{\mathbb{P}}
\newcommand{\bx}{\mathbf{x}}

\newcommand{\bz}{\mathbf{z}}

\newcommand{\bt}{\mathbf{t}}
\newcommand{\bT}{\mathbf{T}}
\newcommand{\ba}{\mathbf{a}}
\newcommand{\bX}{\mathbf{X}}
\newcommand{\bZ}{\mathbf{Z}}
\newcommand{\bu}{\mathbf{u}}

\newcommand{\Gal}{\text{Gal}}

\newcommand{\Aut}{\text{Aut}}
\newcommand{\Frob}{\mathrm{Frob}}
\newcommand{\disc}{\mathrm{disc}}

\mathtoolsset{showonlyrefs}

\title[A galois-dependent polynomial sieve]{Integral points on thin sets of type II: \\ a Galois-group-dependent polynomial sieve}

\author[Bonolis]{Dante Bonolis}
\address{TU Graz, Steyrergasse 30, Graz, Austria 8010}
\email{dante.bonolis@tugraz.at}

\author[Santens]{Tim Santens}
\address{
University of Cambridge, DPMMS, Centre for Mathematical Sciences, Wilberforce Road, Cambridge, CB3 0WB, UK}
\email{ts996@cam.ac.uk}

\author[Woo]{Katharine Woo}
\address{ETH Institute for Theoretical Studies, Scheuchzerstrasse 70, 8006 Z\"urich, Switzerland}
\email{k.woo@eth-its.ethz.ch}

\begin{document}

\maketitle

\begin{abstract}
    Let $F(Y,X_1,\dots,X_n)\in \mathbb{Z}[Y,X_1,\dots,X_n]$ be an absolutely irreducible polynomial with $\deg_Y F\geq 2$, and monic in $Y$. This polynomial defines an affine thin set of type II, and one can count the integral points on the set of bounded height: 
    $$N_1(F,B) := \#\{\mathbf{x}\in \mathbb{Z}^n\cap [-B,B]^n: \exists y \in \mathbb{Z}, F(y,\mathbf{x})=0\}.$$ 
    In this paper, we construct a new variant of the polynomial sieve to upper bound both $N_1(F,B)$ and study the generalized count 
    $$N_e(F,B) := \#\{\mathbf{x}\in \mathbb{Z}^n\cap [-B,B]^n: \exists g(Y,\mathbf{x}) \in \mathbb{Z}[Y] \text{ of degree $e$ s.t. } g(Y,\mathbf{x}) \mid F(Y,\mathbf{x})\}.$$ 
    In particular, for a generic class of polynomials $F(Y,\mathbf{X})$, we show that for all $\epsilon>0$, 
    \begin{equation}
        N_e(F,B) \ll_{F,\epsilon} B^{n-1+\frac{1}{n+1}+\epsilon}.
    \end{equation}
    In doing so, we introduce a new notion of a $n$-genuinely closed extension, building on the theory developed by recent work of Bonolis, Pierce, and Woo of strongly $n$-genuine and $n$-genuine extensions. 
\end{abstract}

\section{Introduction}
Let $F(Y,X_1,\hdots,X_n)\in \Z[Y,X_1,\hdots,X_n]$ be an absolutely irreducible polynomial with $\deg_Y F \geq 2$. Define the following thin set of type II
\begin{equation}
    \Sigma_F := \{\bx\in \Z^n: \exists y\in \Z, F(y,\bx)=0\},
\end{equation}
and the counting function 
\begin{equation}
    N(F,B):= \#\{\bx\in \Z^n\cap [-B,B]^n: \bx\in \Sigma_F\}.
\end{equation}
As discussed by Serre in \cite[p.122]{Ser97}, to count integral points on thin sets of type II in general, it suffices to understand the behavior of $N(F,B)$ as $F$ ranges over absolutely irreducible polynomials.

The trivial bound for $N(F,B)$ is given by $O(B^n)$; since $\deg_Y F\geq 2$, the large sieve gives that for any $\epsilon>0$, $N(F,B) \ll_{F,\epsilon} B^{n-1/2+\epsilon}$ (as implied by both the work of Cohen \cite{Coh81} and Serre \cite{Ser97}). In the affine setting, this bound is sharp -- consider when $F(Y,\bX) = Y^2 - (X_1+\hdots+X_n)$ -- and yet, it is expected that for ``most'' polynomials a stronger bound should hold. There has been recent interest in finding natural classifications of polynomials $F(Y,\bX)$ for which $N(F,B) = o(B^{n-1/2})$. See also the results of \cite{Bon21,BonPie24,BPW25x,HBPie12,Mun09} that improve upon the large sieve bound in certain cases (this set of papers all use a common tool called the polynomial sieve, which we will introduce and modify in \S\ref{sec: poly sieve I} and \S\ref{sec: poly sieve II}).

In the projective setting, on the other hand, it is expected that the stronger bound of 
$$\#\{x\in \Omega(\Q): h(x)\leq B\} \ll_{\Omega,\epsilon} B^{n-1+\epsilon}$$
holds for any projective thin set $\Omega\subset \bP^n$. In the recent work of \cite{BCSSV25x}, Buggenhout, Cluckers, Salberger, Vermeulen, and the second author establish this bound for any projective thin set $\Omega$ that comes from a dominant morphism of degree $\geq 4$. However, in this paper, we focus on the affine setting which comes with extra layers of the aforementioned subtleties. We refer to \cite{BPW25x_sur} for a more complete account of the developments in the projective and affine settings. 

In recent work of the first and last author with Pierce \cite{BPW25x}, it is shown that if $F(Y,\bX)$ is an absolutely irreducible polynomial in $Y^m$ for $m\geq 2$ and is $(1,n)$-allowable over $\Q$ (as defined in \cite[\S1.1]{BPW25x} and is a generic assumption that we will define rigorously below), then there exists a constant $h= h(n,\deg F)\geq 1$ such that for all $\epsilon>0$,
\begin{equation}\label{eq: BPW bound}
    N(F,B) \ll_{n,\deg F,\epsilon} \|F\|^h B^{n-1+\frac{1}{n+1}+\epsilon},
\end{equation}
where $\|F\|$ denotes the maximum absolute value of the coefficients defining $F$.
This was the first instance of a bound beyond the original bound presented by Serre in \cite{Ser97} (which is attributed to Cohen \cite{Coh81}) for thin sets of type II that are singular.
It is further observed that assuming GRH, \eqref{eq: BPW bound} can be shown for any absolutely irreducible polynomial $F(Y,\bX)$ satisfying that $\deg_Y F \geq 2$ (the precise reason for GRH is specified in \cite[Remark 7.2]{BPW25x} and we also shed light on the dependence in \S\ref{sec: poly sieve I}). Using our variant of the polynomial sieve, we are able to sidestep this condition to treat when $F(Y,\mathbf{X})$ is any absolutely irreducible polynomial that is $(1,n)$-allowably closed (another generic assumption)

To understand the condition of $(1,n)$-allowable and $(1,n)$-allowably closed polynomials, let us recall some definitions introduced in \cite{BPW25x} (and \cite[\S1.1]{BPW25x_gen} over a number field). Let $k$ denote a number field. 
\begin{defn}\label{def: n-genuine extension}
    Let $M$ be a finite (nontrivial) extension of $k(X_1,...,X_n)=k(\bX)$. We say   $M$ is an \textit{n-genuine extension} of $k(\bX)$ if for every $G(Y,\bX)\in \mathcal{O}_k[Y,\bX]$ such that $$M = k(\bX)[Y]/(G(Y,\bX)),$$ 
$G(Y,\bX)$ has nonzero degree in each of $Y,X_1,\ldots,X_n$. 
We say that $M$ is a \textit{ strongly $n$-genuine extension} of $k(\bX)$ if for all subextensions $M'$ satisfying  $$k(\bX) \subsetneq M' \subset M,$$
    $M'$ is an $n$-genuine extension of $k(\bX)$.

    Finally, we say that $M$ is a \textbf{$n$-genuinely closed extension} of $k(\bX)$ if the Galois closure of $M$ over $k(\bX)$, denoted as $\Omega$, is strongly $n$-genuine. 
\end{defn}

\begin{defn}\label{def: (1,n) allowable}
    We say an irreducible polynomial $F(Y,\bX)\in \mathcal{O}_k[Y,\bX]$ that is monic in $Y$ is \textit{$(1,n)$-allowable over $k$} if for every linear change of variables $\sigma\in \GL_n(k)$, the polynomial  $F_\sigma(Y,X_1,...,X_n) := F(Y,\sigma(\bX))$ has the property that $k(\bX)[Y]/(F_\sigma(Y,\bX))$ is an $n$-genuine extension of $k(\bX)$. 
    We say that $F(Y,\bX)\in \mathcal{O}_k[Y,\bX]$ is \textit{strongly $(1,n)$-allowable over $k$} if for every linear change of variables $\sigma\in \GL_n(k)$, the polynomial  $F_\sigma(Y,X_1,...,X_n) := F(Y,\sigma(\bX))$ has the property that $k(\bX)[Y]/(F_\sigma(Y,\bX))$ is a strongly $n$-genuine extension of $k(\bX)$. 

    Finally, we say that an irreducible polynomial $F(Y,\bX)\in \mathcal{O}_k[Y,\bX]$ that is monic in $Y$ is \textbf{$(1,n)$-allowably $k'$-closed over $k$} if for every linear change of variables $\sigma\in \GL_n(k)$, the polynomial $F_{\sigma}(Y,X_1,\dots,X_n) := F(Y,\sigma(\bX))$ has the property that $k(\bX)[Y]/(F_{\sigma}(Y,\bX))$ is $n$-genuinely closed over $k'$.

\end{defn}
In \cite{BPW25x}, the notion of a strongly $n$-genuine extension was needed to establish \cite[Theorem 1.3]{BPW25x}, which established a bound of the form \eqref{eq: BPW bound} with a better dependency on $\|F\|$ for strongly $(1,n)$-allowable polynomials over $\Q$; the naturality of this condition was further elaborated on in \cite{BPW25x_gen} where strongly $n$-genuine extensions are connected to the concept of regular extensions and used to give a proof of Cohen's bound \cite{Coh81} for the number of field extensions with specific Galois groups.

The first application of our variant of the polynomial sieve is an estimate independent of GRH of the form \eqref{eq: BPW bound} with the stronger assumption on $F$. 

\begin{thm}\label{thm: completely n allowable}
    Fix $n\geq 2$. Let $F(Y,\bX)\in \Z[Y,\bX]$ be a $(1,n)$-allowably $\overline{\Q}$-closed polynomial over $\Q$ that is monic in $Y$. Then for all $\epsilon>0$,
    \begin{equation}
        N(F,B) \ll_{F,\epsilon} B^{n-1+\frac{1}{n+1}+\epsilon}.
    \end{equation}

    Further, let $\Omega$ denote the splitting field of $F(Y,\bX)$ over $\Q(\bX)$. Let $k = \Omega \cap \overline{\Q}$. Then there exists a constant $c=c(n,\deg F)\geq 1$ such that for all $\epsilon>0$,
    \begin{equation}
        N(F,B) \ll_{k,n,\deg F,\epsilon} \log(\|F\|+2)^{c} B^{n-1+\frac{1}{n+1}+\epsilon}.
    \end{equation}
\end{thm}

\begin{remark}
    We note that the condition on $F(Y,\bX)$ is now a bit of a mouthful. Let us break down the condition: 
    \begin{quote}
        Assume that $F(Y,\bX)$ is monic in $Y$ and satisfies that for any $\sigma\in \GL_n(\Q)$ that $F(Y,\sigma(\bX))$ is $n$-genuinely closed over $\overline{\Q}$.
    \end{quote}
    In particular, requiring that $F(Y,\sigma(\bX))$ be $n$-genuinely closed over $\overline{\Q}$ is a weaker condition than asking for it to be $n$-genuinely closed over $\Q$. Additionally, consider the linear transformations $L\in \GL_n(\Q)$ is less restrictive than asking for all linear transformations in $\GL_n(\overline{\Q})$; it will be shown in the proof that we only need to check finitely many linear conditions $L\in \GL_n(\Q)$ (as in \cite[Theorem 6.4]{BPW25x}).
\end{remark}
\begin{remark}
    We also note that there is an implied dependency on $k$ in the constant in Theorem \ref{thm: completely n allowable}; if we were to assume that the Dedekind zeta function of $k$ satisfies GRH then this implied dependency on $k$ can be removed. Further, the effective version of the Chebotarev density theorem from the work of Frei, Sofos, and Widmer \cite{FSW}, assuming the quasi-Riemann Hypothesis for Hecke $L$-functions by \cite{hexagon:2610.00200v2} (building on the announcement for $\zeta(s)$ of \cite{OAI:The-Quasi-Riemann-Hypothesis-October-5-2026}), is sufficient to remove the implied dependency on $k$ in Theorem \ref{thm: completely n allowable} and the assumption of GRH in \cite{BPW25x}. 

    The original motivation of this paper was to remove the GRH condition for the sieve weights chosen in \cite{BPW25x} and the proof was completed before the announcement of QRH($\delta$) by OpenAI and AxiomMath and the later announcement of GRH by Levent Alp\"oge and Anthropic. While this original motivation may prove unnecessary, we see from Theorem \ref{thm: d-factor} that this new variant of the polynomial sieve has other interesting applications. 
\end{remark}

Our second application is to count when $F(Y,\bX)$ has a degree $e$-factor. Define the set: 
\begin{equation}
    \Sigma_{F,e} = \#\{\bx\in \Z^n: \exists g(y)\in \Z[y] ,\deg g = e \text{ s.t. }g(y)\mid F(y,\bx)\}. 
\end{equation}
If $e=1$, then $\Sigma_{F,e} = \Sigma_F$. Consider the counting function 
\begin{equation}
    N_e(F,B): = \#\{\bx\in \Z^n\cap [-B,B]^n: \bx\in \Sigma_{F,e}\}.
\end{equation}
We can similarly give nontrivial bounds for $N_e(F,B)$ using the same methods. 
\begin{thm}\label{thm: d-factor}
    Fix $n\geq 2$. Let $F(Y,\bX)\in \Z[Y,\bX]$ be a $(1,n)$-allowably $\bar{\Q}$-closed polynomial over $\Q$ that is monic in $Y$. Let $e<d=\deg_Y F$. Let $\Omega_F$ denote the splitting field of $F$, $k=\Omega_F\cap \overline{\Q}$, and $G = \Gal(\Omega_F/k)$. Assume that satisfies that there exists some $g\in G\subset S_d$ such that $g$ fixes no subset of $\{1,\dots,d\}$ of size $e$. Then for all $\epsilon>0$, 
    \begin{equation}
        N_e(F,B)\ll_{F,\epsilon} B^{n-1+\frac{1}{n+1}+\epsilon}.
    \end{equation}
    Further, let $\Omega$ denote the splitting field of $F(Y,\bX)$ over $\Q(\bX)$. Let $k= \Omega\cap \bar{\Q}$. Then there exists a constant $c=c(n,\deg F)\geq 1$ such that for all $\epsilon>0$, 
    \begin{equation}
        N_e(F,B)\ll_{k,n,\deg F,\epsilon} \log (\|F\|+2)^c B^{n-1+\frac{1}{n+1}+\epsilon}.
    \end{equation}
\end{thm}
\begin{remark}\label{rem: HIT}
    Let $F(Y,\bX)$ be a $(1,n)$-allowably $\overline{\Q}$-closed polynomial over $\Q$ that is monic in $Y$. Let $d = \deg_Y F$. Assume that the Galois group $G$ of $F$ over $k=\Omega_F\cap \overline{\Q}$ contains a $d$-cycle. Since 
    \begin{equation}
        \#\{\bx\in \Z^n \cap [-B,B]^n: F(Y,\bx) \text{ is reducible}\} \leq \sum_{e=1}^{d/2} N_e(F,B),
    \end{equation}
    by Theorem \ref{thm: d-factor}, we obtain a quantitative form of Hilbert irreducibility for these polynomials. That is, for all $\epsilon>0$, 
    \begin{equation}
        \#\{\bx\in \Z^n \cap [-B,B]^n: F(Y,\bx) \text{ is reducible}\} \ll_{F,\epsilon} B^{n-1+\frac{1}{n+1}+\epsilon}.
    \end{equation}
\end{remark}

\subsection{Organization}
First, in \S\ref{sec: poly sieve I}, we give an outline of the framework around the polynomial sieve and explain how GRH appears in the application of the version applied in \cite{BPW25x}. In \S\ref{sec: Frobenian}, we introduce Frobenian functions and construct our new sieve weights, which are worked out further in \S\ref{sec: poly sieve II}. In \S\ref{sec: poly sieve II}, we follow the proof of \cite{BPW25x} until the point of needing to handle the linear strata; for this, we work out a new notion of being \textit{$n$-genuinely closed} in \S\ref{sec: n-genuinely closed}. Finally in \S\ref{sec: n-genuinely closed}, we complete the proof of the second moment bound and hence Theorem \ref{thm: completely n allowable}. In the last section (\S\ref{sec: examples and genericity}) we will give examples of some $n$-genuinely closed polynomials and demonstrate that being $(1,n)$-allowably closed is a generic condition.

\subsection{Notation}
We let $\mathscr{P}$ denote the set of all primes and the letter $p$ and $q$ will always denote a prime number. We use the notation that $\bx_I = (x_i)_{i\in I}$ denotes a vector with indices indexed by the set $I$. We will use Vinogradov notation throughout the paper ($\ll$ and $O(\cdot)$) where all implicit constants are allowed to depend arbitrarily on $n$ and $\deg F$.

\section{Background on the polynomial sieve}\label{sec: poly sieve I}
We do not claim that this paper will be self-contained; we suggest this paper to be read with \cite{BPW25x} in hand. However, we will try to elucidate the points where this proof diverges. The main place is the application of the polynomial sieve.

Let us outline the main idea of the polynomial sieve. Given a polynomial $F(Y,\bX)$, the goal is to find weights 
\begin{equation}
    w_F: \mathscr{P}\times \Z^n \rightarrow \R
\end{equation}
and a set of primes $\mathcal{P}\subset \mathscr{P}$ 
such that three identities are satisfied: 
\begin{enumerate}
    \item \label{condition 1}There exists a constant $C>0$ such that $|w_F(p,\bx)| \leq C$ for all pairs $(p,\bx)\in \mathcal{P}\times \Z^n.$
    \item \label{condition 2}The following upper bound holds: \begin{equation}\label{eq: poly sieve upper bound goal}
    N(F,B) = \sum_{\bx\in \Z^n \cap [-B,B]^n} \mathbf{1}_{\exists y \in \Z: F(y,\bx)=0} \leq \sum_{\bx\in \Z^n \cap [-B,B]^n} \left(\frac{1}{|\mathcal{P}|}\sum_{p\in \mathcal{P}} w_F(p,\bx)\right)^2 =: S_w(F,B),
\end{equation}
\item \label{condition 3}For $\bx\in \Z^n \cap [-B,B]^n$ satisfying that there does not exist $y\in \Z$ such that $F(y,\bx)=0$, the following bound holds uniformly:
\begin{equation}\label{eq: poly sieve bound for nontriviality}
    \sum_{p\in \mathcal{P}} w_F(p,\bx) = o(|\mathcal{P}|).
\end{equation}
\end{enumerate}

These three conditions are our goals when making a choice of sieve weights; however, they are not all necessary. The equation \eqref{eq: poly sieve upper bound goal} is the \textbf{only} inequality that truly matters for our application, in that as long as one can bound $S_w(F,B)$ nontrivially, this will immediately give a nontrivial upper bound for $N(F,B)$. We add condition (\ref{condition 3}), i.e. a uniform bound \eqref{eq: poly sieve bound for nontriviality}, as a goal for our choices of $w_F(p,\bx)$ in order to give us hope that $S_w(F,B)$ is a good approximation of $N(F,B)$; it is not necessary for concluding an upper bound on $N(F,B)$ though. Combining condition (\ref{condition 1}), (\ref{condition 2}), and (\ref{condition 3}) above gives that 
\begin{equation}
    N(F,B)\leq S_w(F,B) \ll o(B^n) + \sum_{\substack{\bx\in \Sigma_F\cap [-B,B]^n}} \left(\frac{1}{|\mathcal{P}|}\sum_{p\in \mathcal{P}} w_F(p,\bx)\right)^2. 
\end{equation}
Under a good choice of sieve weights, we expect that for some $C'>0$, $\sum_{p\in \mathcal{P}} w_F(p,\bx) \geq C' |\mathcal{P}|$ for those $\bx\in \Sigma_F$.
The $o(B^n)$ term can be further improved if \eqref{eq: poly sieve bound for nontriviality} can be improved quantitatively.

\begin{example}[The square sieve]\label{ex: square sieve}
In \cite{HB84}, Heath-Brown establishes the square sieve as a method for counting the number of $\bx$ in some box $\Z^{n}\cap[-B,B]^n$ such that $f(\bx)$ is a square and the set of primes $\calP=\scrP\cap [P,2P]$ in any dyadic region with $P\gg \log B$. In this example, the weights chosen are Legendre symbols: 
\begin{equation}
    w(p,\bx) = \left(\frac{f(\bx)}{p}\right).
\end{equation}
It is clear that (1) holds in this case. For (2), we see that 
\begin{equation}
    \#\{\bx\in [-B,B]^n: f(\bx) = \square\} \leq \sum_{\bx\Z^{n}\cap\in [-B,B]^n} \left(\frac{1}{|\calP|}\sum_{p\in\calP}w(p,\bx)\right)^2,
\end{equation}
since if $f(\bx)=\square$ then $\left(\frac{f(\bx)}{p}\right)=1$ for any prime $p\nmid f(\bx)$ (note that there are at most $\ll \log B$ primes for which $p\mid f(\bx)$). For (3), we claim that 
\begin{equation}
    \sum_{p\in [P,2P]} \left(\frac{f(\bx)}{p}\right) = o_{\bx}(|\calP|).
\end{equation}
Indeed, by splitting into primes $1 \bmod 4$ and $3\bmod 4$ and using quadratic reciprocity, this follows from the fact that $L(1,\chi_{|f(\bx)|}) \neq 0$. The square sieve has since been developed further and used in many applications towards arithmetic problems; we refer to \cite[\S1.2.1]{BonPie24} for some examples.
    
\end{example}

\begin{example}[The power sieve]\label{ex: power sieve}
The square sieve has been generalized to count those $\bx$ such that $f(\bx)$ is a $r$th power for $r>1$. Indeed, a formulation was made by Munshi in \cite{Mun09} with 
\begin{equation}
    w(p,\bx) = \theta_p\left( f(\bx)^{\frac{p-1}{r}}\right),
\end{equation}
where $\theta_p:\F_p^\times \rightarrow \mu_{p-1}$ is a (noncanonical) isomorphism and $\calP =\scrP \cap  [P,2P] \cap \{p\equiv 1 \bmod r\},$ for $P\gg \log B.$ For similar reasons, these sieve weights will satisfy (1) and (2). 
    
\end{example}

In \cite{BPW25x}, Bonolis, Pierce and Woo apply the polynomial sieve developed in the work of Bonolis and Pierce \cite{BonPie24} that breaks the barrier of separation of variables. For the absolutely irreducible polynomial $F(Y,\bX)$, choose the sieve weights: 
\begin{equation}\label{eq: BP sieve weights}
    w_F(p,\bx) = \#\{y\in \F_p: F(y,\bx_p) =0\} - 1,
\end{equation}
where $\bx_p$ denotes the reduction of $\bx$ in $\F_p$. For $p\geq \deg_Y F$, the sieve weights satisfy that $w_F(p,\bx)\leq \deg_Y F$; hence if $\mathcal{P}\subset (\deg_Y F, \infty]\cap \mathscr{P}$, condition (\ref{condition 1}) is satisfied. 

Next we look at condition (\ref{condition 3}) -- again, this condition is \textbf{not} necessary for applications of the sieve, only for peace of mind. Fix $\bx\in \Z^n\cap [-B,B]^n$ satisfying that there are no integral solutions to $F(Y,\bx)=0$. By the Chebotarev density theorem, it straightforward to see that for $P=B^{\alpha}$ and $B\rightarrow\infty$, 
\begin{equation}
    \sum_{p\in [P,2P]\cap \mathscr{P}} w_F(p,\bx) = o_{K_\bx}( P(\log P)^{-1}),
\end{equation}
where $K_\bx$ is the splitting field of $F(Y,\bx)$. Assuming GRH, one can show that 
\begin{equation}
    \sum_{p\in [P,2P]\cap \mathscr{P}} w_F(p,\bx) = O_{\deg F}( P^{1/2}(\log P)) + O_{\deg F}(P^{1/2}|\log(\textrm{disc}(K_\bx))|).
\end{equation}
Since $\textrm{disc}(K)$ only grows polynomially in $\bx$, and hence $B$, condition (\ref{condition 3}) is satisfied assuming GRH.
Condition (\ref{condition 3}) is not needed for the statement of the polynomial sieve and we can take the conditional statement as a good faith reason to believe that $w_F(p,\bx)$ is an advantageous choice of sieve weight.

Finally, we consider the only inequality of relevance: \eqref{eq: poly sieve upper bound goal}. It is clear that if there exists some $\delta_F>0$ such that for all $\bx\in \Sigma_F \cap [-B,B]^n$, 
\begin{equation}
    \sum_{p\in \mathcal{P}} w_F(p,\bx) \geq \delta_F |\mathcal{P}|,
\end{equation}
then \eqref{eq: poly sieve upper bound goal} will hold. If $F(Y,\bX)$ is a polynomial in $Y^m$ for $m\geq 2$, then for $p\equiv 1 \bmod m$ such that $p\nmid F(0,\bx)$, 
\begin{equation}
\#\{y\in \F_p: F(y,\bx_p)=0\} \geq m\mathbf{1}_{\exists y \in \F_p, F(y,\bx_p)=0} \geq m \mathbf{1}_{\exists y\in \Z, F(y,\bx)=0}.
\end{equation}
So by taking $\mathcal{P} = \{p\in \mathscr{P}\cap[P,2P]: p\equiv 1 \bmod m\}$ and $P=B^\alpha$ for $\alpha>0$, \eqref{eq: poly sieve upper bound goal} is satisfied.

However, when $m=1$, the above trick is no longer sufficient and one turns to the Chebotarev density theorem again. For any $\bx\in \Z^n$ such that $F(Y,\bx)$ has an integral solution, the Chebotarev density theorem (the effective version as shown in \cite{LagOdl77}) implies that 
\begin{equation}
    \sum_{p\in  [P,2P]} w_F(p,\bx) \geq  c_{F(Y,\bx)}\frac{P}{\log P} + o_{\bx}(P(\log P)^{-1}),
\end{equation}
where $c_{F(Y,\bx)} =-1 + \#\{\textrm{irreducible factors of }F(Y,\bx)\text{ over }\Q\}$.
This error term can be made quantitative, but it depends on the zeros of the Dedekind zeta function for $F(Y,\bx)$, and hence it depends on the discriminant of $F(Y,\bx)$ -- this is an issue since the discriminant will grow polynomially with $B$. So, to establish \eqref{eq: poly sieve upper bound goal} for $m=1$, we must assume a polylogarithmic dependency on $\disc(F(Y,\bx))$, which will be given to us by GRH. It is of note that we did not require the squareroot cancellation property of GRH. This issue is further discussed in \cite[Remark 7.3]{BPW25x}.\footnote{We observe that the effective Chebotarev density theorem in \cite{FSW} provides the required dependency on the discriminant required for \eqref{eq: poly sieve upper bound goal}, assuming the verification of the claim of QRH($\delta$) for Hecke $L$-functions by \cite{hexagon:2610.00200v2}. However, since the new variant of the polynomial sieve discussed in this paper is unconditional, we have not replaced the historical discussion of the polynomial sieve to reflect these new developments. }

In this paper, we will choose a different sieve weight function $w_F$. Our construction will use Frobenian functions and Vieta varieties, which we dedicate the next section to introducing.

\section{Frobenian functions}\label{sec: Frobenian}

\subsection{Motivation}
We start with the simple observation that for any prime $p$ and any $\bx\in \Z^n$,
\begin{equation}
    \mathbf{1}_{\exists y\in \Z, F(y,\bx)=0} \leq \mathbf{1}_{\exists y\in \F_p, F(y,\bx_p)=0}.
\end{equation}
Thus, if we chose the weight function $w_F(p,\bx)$ to be 
\begin{equation}
    w_F(p,\bx) = \mathbf{1}_{\exists y \in \F_p, F(y,\bx_p)=0},
\end{equation}
then \eqref{eq: poly sieve upper bound goal} would automatically hold, as would condition (\ref{condition 1}). However, it is not clear that condition (\ref{condition 3}) holds for this choice of a weight function. Indeed by the Chebotarev density theorem, one expects that for any $\bx\in \Z^n$
\begin{equation}
    \sum_{p\in [P,2P]} \mathbf{1}_{\exists y\in \F_p, F(y,\bx_p)=0} \gg_\bx \frac{P}{\log P};
\end{equation}
this fact lends evidence that we should not expect (\ref{condition 3}) to be true for this choice of a  weight function. Our goal is then to find an appropriate correction factor; in other words, we want to find 
\begin{equation}
    s(p):\mathscr{P}\rightarrow \R,
\end{equation}
such that the choice
\begin{equation}w_F(p,\bx) = \mathbf{1}_{\exists y\in \F_p:F(y,\bx_p)=0} - s(p)\end{equation}
is a sieve weight function satisfying conditions (\ref{condition 1}), (\ref{condition 2}), and (\ref{condition 3}).

\subsection{Frobenian functions}
We begin by recalling the definition of Frobenian functions -- we refer the reader to \cite[\S3.3]{Ser12} for a more complete treatment. In particular, in \cite[\S9.3.3]{Ser12}, Frobenian functions over varieties are discussed.

\begin{defn}
    Let $\rho:\mathscr{P} \rightarrow\C$ be a function. We say that $\rho$ is a \textbf{Frobenian function} if there exists a Galois extension $K/\Q$ with Galois group $G$, a class function $\varphi:G\rightarrow\C$, and a set $S$ of primes containing those that ramify in $K$ such that for all $p\in \mathscr{P}-S$, 
    \begin{equation}
        \rho(p) = \varphi(\Frob_p),
    \end{equation}
    where $\Frob_p\in G$ is the Frobenius element of $p$. 
\end{defn}

\begin{example}
    Let $\chi:\Z\rightarrow\C^*$ be a Dirichlet character of modulus $m$. Then $p\mapsto \chi(p)$ is a Frobenian function. To see this, take $K = \Q(\zeta_m)$, $S = \{p\mid m\}$, and $\varphi\in (\Z/m\Z)^*$. Thus, in \cite{HB84,Mun09} (i.e. Examples \ref{ex: square sieve} and \ref{ex: power sieve}), the sieve weights chosen are Frobenian functions.   
\end{example}

We claim that similarly $\mathbf{1}_{\exists y\in \F_p, F(y,\bx_p)=0}$ is a Frobenian function. 
\begin{lemma}\label{lem: indicator function is frobenian}
    Let $F(Y,\bX)\in \Z[Y,\bX]$ be an irreducible polynomial. Then for any fixed $\bx\in \Z^n$ satisfying that $\disc(F(Y,\bx))\neq 0$, the function 
    \begin{equation}
        \rho(p) = \mathbf{1}_{\exists y\in \F_p, F(y,\bx_p)=0}
    \end{equation}
    is a Frobenian function. 
\end{lemma}
\begin{proof}
    Let $K$ denote the splitting field of the polynomial $F(Y,\bx)$, $G$ the Galois group, and $\Frob_p$ be the Frobenius element of $p$ in $K$. Let $S$ be a finite set of primes containing those dividing the discriminant of $F(Y,\bx)$. Then the number of solutions to $F(Y,\bx_p)=0\bmod p$ is determined by the number of fixed points of $\Frob_p$, when viewed as a permutation. Define $\varphi:G\rightarrow \C$ as the function
    \begin{equation}
        \varphi(g) = \mathbf{1}_{g \textrm{ has a fixed point}}.
    \end{equation}
    Then since the number of fixed points of a permutation is an invariant of a conjugacy class, $\varphi$ is a class function. Thus, $\rho(p) = \varphi(\Frob_p)$ for $p\not\in S$ and hence is a Frobenian function. 
\end{proof}

Now that we have established that $\mathbf{1}_{\exists y\in \F_p, F(y,\bx_p)=0}$ is a Frobenian function, it remains to construct our correction factor $s(p):\mathscr{P}\rightarrow\R$. It turns out that a suitable construction is to use the ``$s$-invariants'' developed by Loughran, Skorobogatov, and Smeets in \cite{LSS20}. First, we will write down a more explicit decomposition for $w_F(p,\bx)$ that will be useful for the post-sieve arguments and also give us a concrete definition for $s(p)$. Afterwards, we will discuss how this definition compares to the ``$s$-invariant'' of the Frobenian function. We remark that when $F(Y,\bX)=f(Y)-G(\bX)$, with $f\in \Z[Y]$ of degree at least $2$, and $G\in\Z[\bX]$ a nonsingular homogeneous form, the weights used are the same as in \cite{Bon21}.

\subsection{Vieta varieties and twisted Vieta varieties}

Given a polynomial 
\begin{equation}
    F(Y,\bX) = Y^d + a_{d-1}(\bX) Y^{d-1}+\dots + a_0(\bX),
\end{equation}
we define the corresponding Vieta variety which will parameterize all of the roots of $F(Y,\bX)$. 
\begin{defn}
    The \textit{Vieta variety} of an irreducible polynomial $F(Y,\bX)\in \Z[Y,\bX]$, monic in $Y$, is denoted as $\calV_F\subset \A^{n+d}$ and given by the equations:
    \begin{equation}\label{eq:vieta_equations}
        \begin{array}{c}
            Z_1+\dots+Z_d = -a_{d-1}(\bX) \\
            \sum_{i< j}Z_iZ_j = a_{d-2}(\bX) \\ 
            \vdots \\
            Z_1\dots Z_d = (-1)^{d}a_0(\bX).
        \end{array}
    \end{equation}
\end{defn}
Indeed, the Vieta variety of $F(Y,\bX)$ will parameterize ordered tuples of the roots of $F(Y,\bX)$. Given the map $\eta:\calV_F \rightarrow \A^n$ that sends $(\bX,Z_1,\dots,Z_d) \mapsto \bX$, we know that, after base changing to $\overline{\Q}$, $\eta^{-1}(\bx)$ will contain all ordered tuples of the roots of the polynomial $F(Y,\bx)=0$. 
\begin{remark}
    This variety is the same as the \emph{$S_d$}-closure of the finite cover of $\A^n_{\Z}$ defined by $F$, in the sense of \cite{BharSatr14}.
\end{remark}

From Lemma \ref{lem: indicator function is frobenian}, we know that $\mathbf{1}_{\exists y\in \F_p: F(y,\bx_p)=0}$ is a Frobenian function for those $\bx$ satisfying $\disc(F(Y,\bx))\neq 0$. Define the open subscheme:
\begin{equation}
    \calU = \{\bx : \disc(F(Y,\bx)) \neq 0\} \subset \A^n_{\Z}.
\end{equation}
We will later throw out those $\bx\in \Z^n$ where $\disc(F(Y,\bx)) = 0$ in the sieving process. For any $\bx \in \Z^n$ with $\disc(F(Y,\bx)) \neq 0$, there are only finitely many primes $p$ where $\bx\not\in \calU(\F_p)$; indeed there are $O(\log B/\log\log B)$ such primes when $\bx\in [-B,B]^n$. Equipped with this notation, let us now establish some properties of our Vieta variety.

\begin{lemma}\label{lem:components_Vieta_variety}
    Let $G \subset S_d$ be the Galois group of $F(Y,\bX) \in \Q(\bX)[Y]$ and $H \subset G$ the Galois group of $F(Y,\bX) \in \overline{\Q}(\bX)[Y]$. 
    The number of irreducible components of $\mathcal{V}_F$ over $\Q$ is $d!/|G|$ and the number of irreducible components of $\calV_F$ over $\overline{\Q}$ is $d!/|H|$.
\end{lemma}
\begin{proof}
    We have $\dim \calV_F = n$ as it is a finite cover of $\A^n$. It is defined by $d$ equations in $n + d$ variables so every irreducible component has dimension $n$. The generic points of irreducible components thus map to the generic point of $\A^n$, conversely every point lying above the generic point of $\A^n$ defines an irreducible component. 

    Let $\bx \in \A^n$ be the generic point, the generic fiber $\eta^{-1}(\bx)$ is the finite \'etale scheme given by the spectrum of the algebra $L_F$ which is defined as $\Q(\bX)[Z_1, \dots, Z_d]$ modulo the Vieta equations \eqref{eq:vieta_equations}.

    Let $M/\Q(\bX)$ be the Galois closure of $\Q(\bX)[Y]/F(Y, \bX)$. We have $L_F \cong M^{\ell}$ for some $\ell$, as explained in \cite[\S4]{BharSatr14}. We thus have that $\Spec L_F = \Spec M^{\ell}$ is given by a disjoint union of $\ell$ copies of $\Spec M$, in particular it has $\ell$ points. So, the number of irreducible components of $\calV_F$ over $\Q$ is $$\ell = \frac{\dim_{\Q(\bX)} L_F}{\dim_{\Q(\bX)} M}.$$ We get the first claim of the lemma since $|G| = [M : \Q(\bX)]$ and $\dim_{\Q(\bX)} L_F = d!$. 
    
    Following the same argument for $\overline{\Q}(\bX)$, we also see that the number of irreducible components over $\overline{\Q}$ is $d!/|H|$. 
\end{proof}

\begin{lemma}\label{lem: vieta variety and frobenius element}
Let $p$ be a prime and let $\eta:\calV_F\rightarrow \A^n$ be the map $(\bx,z_1,\dots,z_d)\mapsto \bx$. For an element $\bx\in \calU(\F_p)$, let $[\Frob_{\bx,p}]$ denote the conjugacy class of the Frobenius element at $\bx$ in $S_d$, i.e. the action of Frobenius on the roots of $F(Y,\bx)=0$ over $\overline{\F}_p.$ 

Then, $\bx\in \eta(\calV_F(\F_p))$ if and only if $[\Frob_{\bx,p}] = 1$. Further, if this is the case, then $|\eta^{-1}(\bx)| = d!$.
    
\end{lemma}
\begin{proof}
    Since $\bx\in \calU(\F_p)$, all of the roots of $F(Y,\bx)=0$ over $\overline{\F}_p$ are distinct. Assume that $\bx\in \eta(\calV_F(\F_p))$. Then, the roots of $F(Y,\bx)=0$ all sit in $\F_p$, and hence $\Frob_{\bx,p}$ must act trivially on the roots -- hence, $[\Frob_{\bx,p}]=1$. In the other direction, if $[\Frob_{\bx,p}]=1$, then $\Frob_p$ preserves all of the roots of $F(Y,\bx)=0$ over $\overline{\F}_p$; since $\Frob_p$ will generate the Galois group of $F(Y,\bx)$ over $\F_p$, this forces all of the roots of $F(Y,\bx)$, denoted as $z_1,\dots,z_d\in \overline{\F}_p$, to lie in $\F_p$. Hence, $(\bx,z_1,\dots,z_d) \in \calV_F(\F_p)$ and $\bx\in \eta(\calV_F(\F_p))$. 

    Finally, if $\bx\in \eta(\calV_F(\F_p))$, then indeed for any $\sigma\in S_d$, $(\bx,z_{\sigma(1)},\dots,z_{\sigma(d)})\in \calV_F(\F_p)$. So, $|\eta^{-1}(\bx)| = |S_d|=d!.$ 
\end{proof}

Next, for any conjugacy class $C\subset S_d$, we want to establish ``twisted'' forms of the Vieta variety that detect when $[\Frob_{\bx,p}]=C$. Let us first state our proposition of their existence. 

\begin{prop}\label{prop: existence of twisted variety}
    Let $F(Y,\bX)\in \Z[Y,\bX]$ be an irreducible polynomial, monic in $Y$, and of degree $d$ in $Y$. Let $p$ be a prime and $C\subset S_d$ denote a conjugacy class. Then there exists a variety $\calV_{F,C}\subset \A^{n+d}_{\F_p}$ and a map $\eta_C:\calV_{F,C}\rightarrow\A^n_{\F_p}$ satisfying the following properties:
    \begin{enumerate}
        \item  $\calV_{F,1} = \calV_F$ and $\eta_1 = \eta$. 
        \item Let $\bx\in \calU(\F_p)$. Let $[\Frob_{\bx,p}]$ denote the conjugacy class of the Frobenius element at $\bx$ in $S_d$. Then $\bx\in \eta_C(\calV_{F,C}(\F_p))$ if and only if $[\Frob_{\bx,p}]=C$. 
        \item Then, 
        \begin{equation}
            (\calV_{F,C})_{\overline{\F}_p} \cong (\calV_F)_{\overline{\F}_p}.
        \end{equation}
        Further, this isomorphism holds over $\F_{p^{d!}}.$ 
    \end{enumerate}
\end{prop}

Let us begin our construction of $\calV_{F,C}$. For a given conjugacy class $C$, we have an associated unordered tuple $(d_1,\dots,d_k)$ such that $d_1+\dots+d_k=d$ that give the lengths of the cycles that a representative of $C$ contains. 
Define the vector space of $\F_p$ determined by $C$:
\begin{equation}
    W_C = \prod_{i=1}^k \F_{p^{d_i}}.
\end{equation}
Observe that $W_C/\F_p$ is a finite \'etale algebra over $\F_p$. We claim that for any separable polynomial $f(x)\in \F_p[x]$ of degree $d$, 
\begin{equation}
    \F_p[x]/f(x) \cong W_C
\end{equation}
if and only if $\Frob_p$ acts on the roots of $f$ as an element of $C$. Indeed, this follows from an application of the Chinese remainder theorem and the classification of finite fields. 

Given an element $\alpha=(\alpha_1,\dots,\alpha_k)\in W_C$, there is an action on $W_C$ given by 
\begin{equation}
    (\alpha_1,\dots, \alpha_k) \cdot (w_1,\dots,w_k) = (\alpha_1w_1,\dots, \alpha_kw_k),
\end{equation}
where the multiplication occurs in each individual component $\F_{p^{d_i}}.$ As $W_C$ is a $d$-dimensional vector space of $\F_p$, this associates to $\alpha\in W_C$ an element of $M_\alpha \in \textrm{Mat}_d(\F_p)$ (which will depend on the choice of basis for $W_C)$ and a characteristic polynomial $\det(\lambda I_d - M_\alpha)$ (which is independent of the choice of basis). We define the following coefficient functions:
\begin{equation}
    \det(\lambda I_d - M_{\alpha}) = \lambda^d + c_{d-1}(\alpha)\lambda^{d-1} + \dots + c_{0}(\alpha)\in \F_p[\lambda].
\end{equation}
Additionally, note that $c_i(\alpha)$ defines a degree $d - i$ polynomial in $\alpha$.

\begin{defn}
    Let $V$ be a finite dimensional vector space over a field $k$ and $V^{*} := \mathop{\mathrm{Hom}}(V, k)$ the dual vector space. Let $k[V^{*}] := k \oplus V^{*} \oplus \mathop{\mathrm{Sym}}^2 V^{*} \oplus \cdots $ be the ring of polynomial functions on $V$. We define the \emph{affine scheme} $\A(V) := \mathop{\mathrm{Spec}} k[V^*]$.
\end{defn}
\begin{example}
    We note that $\A(V)(k) = V$ and $\A(k^n) = \A^n$.
\end{example}

Now, we are prepared to define our candidate ``twisted'' Vieta varieties. 
\begin{defn}\label{def: twisted Vieta variety}
    Let $F(Y,\bX)\in \Z[Y,\bX]$ be an irreducible polynomial that is monic and of degree $d$ in $Y$:
    \begin{equation}
        F(Y,\bX) = Y^d + \sum_{i=0}^{d-1} a_i(\bX) Y^i.
    \end{equation}Given a conjugacy class $C\subset S_d$, define the \textit{twisted Vieta variety} $\calV_{F,C}\subset \A^{n}\times \A(W_C)$ to be defined by the equations:
    \begin{equation}
        (\bx,\alpha)\in \A^n\times \A(W_C): c_i(\alpha) = a_{i}(\bx) \textrm{ for }i=0,\dots,d-1.
    \end{equation}
    Define the map $\eta_C:\calV_{F,C} \rightarrow \A^n$ by $(\bx,\alpha)\mapsto \bx$. 
\end{defn}

It remains to check that this candidate satisfies the properties laid out in Proposition \ref{prop: existence of twisted variety}. 
\begin{proof}[Proof of Proposition \ref{prop: existence of twisted variety}]

    (1) Let $C = 1$; in this case, $W_C = \F_p^d$ and $\A(W_C) = \A^d$. Let us take an element $(z_1,\dots,z_d)\in W_C$. The associated matrix to multiplication by $(z_1,\dots,z_d)$ is the diagonal matrix $\textrm{diag}(z_1,\dots,z_d)$ and thus 
    \begin{equation}
        \det(\lambda I_d -M_{(z_1,\dots,z_d)}) = \prod_{i=1}^d (\lambda-z_i) = \lambda^d - (z_1+\dots+z_d)\lambda^{d-1} + \dots + (-1)^d z_1\dots z_d .
    \end{equation}
    Thus, the equations that $c_i((z_1,\dots,z_d)) = a_i(\bX)$ match the equations that determine the Vieta variety $\calV_F$ and we have that $\calV_{F,1} = \calV_F$ and $\eta_1 = \eta$. 

    (2) Let $p$ be a prime and $\bx\in \calU(\F_p)$. We claim that $\bx\in \eta_C(\calV_{F,C}(\F_p))$ if and only if $\F_p[y]/F(y,\bx)\cong W_C$. From this claim, it is immediate that this occurs if and only if $[\Frob_{\bx,p}]=C$. Definitionally, $\bx \in \eta_C(\calV_{F,C}(\F_p))$ if and only if there exists $\alpha\in W_C$ such that $(\bx,\alpha) \in \calV_{F,C}(\F_p)$ and hence $\det(\lambda I_d - M_\alpha) = F(\lambda,\bx).$ If such an $\alpha$ exists, the map $\F_p[y]/F(y,\bx) \rightarrow W_C$ given by $y\mapsto \alpha$ is well-defined and an isomorphism. Thus, if $\bx\in \eta_C(\calV_{F,C}(\F_p))$, then $\F_p[y]/F(y,\bx) \cong W_C.$ In the other direction, if $\F_p[y]/F(y,\bx)\cong W_C$, then there exists some $\alpha'\in W_C$ that is the image of $y$ under the isomorphism. Since $F(\alpha',\bx)=0$ and $F(\lambda,\bx)$ is a degree $d$ polynomial in $\lambda$, we must have that $\det(\lambda I_d-M_{\alpha'}) = F(\lambda, \bx)$. So, $(\bx,\alpha')\in \calV_{F,C}$ and $\bx\in \eta_C(\calV_{F,C}(\F_p))$ as desired. 

    (3) We note that for any conjugacy class $C\subset S_d$, we have that 
    \begin{equation}
        W_C \otimes_{\F_p} \overline{\F}_p \cong \overline{\F}_p^d, \quad W_C \otimes_{\F_p} \F_{p^{d!}} \cong \F_{p^{d!}}^d.
    \end{equation}
    Thus, $\calV_{F,C} \cong \calV_{F}$ for any conjugacy class $C\subset S_d$. 
    
\end{proof}

\begin{lemma}\label{lem: twisted varieties give Frobenian functions}
    Let $p$ be a prime and $C\subset S_d$ a conjugacy class. For all $\bx_p \in \mathcal{U}(\F_p)$, we have $|\eta_C^{-1}(\bx_p)(\F_p)| = |\Aut(W_C)|$. 
\end{lemma}
\begin{proof}
    We claim that if $\bx_p\in \eta_C(\calV_{F,C}(\F_p))$, then $|\eta_C^{-1}(\bx_p)| = |\Aut(W_C)|$. Note that the elements of $\eta_C^{-1}(\bx_p)$ by definition correspond to the elements $\alpha\in W_C$ such that $F(\alpha,\bx_p)=0$. Additionally, $W_C \cong \F_p[Y]/F(Y,\bx_p)$, hence $\Aut(W_C)$ acts simply and transitively on the set of such roots $\alpha$, and thus $|\eta^{-1}(\bx_p)| = |\Aut(W_C)|$. 
\end{proof}

\begin{remark}
    It can also be shown that if $\sigma\in C$ is an element of $S_d$ and $\textrm{Cen}(\sigma)$ denotes its centralizer in $S_d$, then $|\textrm{Cen}(\sigma)| = |\Aut(W_C)|.$ Further, $|S_d|=d! = |C|\cdot |\textrm{Cen}(\sigma)|.$
\end{remark}

\subsection{Decomposition of the weight function $w_F(p,\bx)$}

Let us now decompose our proposed weight function $w_F(p,\bx)$ in a way that will be advantageous for certain post-sieve computations.
\begin{prop}\label{prop: decomposition of the weight}
    Let $\bx\in \calU(\Z)$. Then for any prime $p$ not dividing $\disc(F(Y,\bx))$, we have that 
    \begin{equation}
        \mathbf{1}_{\exists y\in \F_p: F(y,\bx_p)=0} = \sum_{\substack{C\subset S_d \\ C \textrm{ has a 1-cycle}}} |\Aut(W_C)|^{-1} |\eta_C^{-1}(\bx_p)| 
    \end{equation}
\end{prop}
\begin{proof}
    We note that there exists some $y\in \F_p$ such that $F(y,\bx_p)=0$ if and only if $[\Frob_{\bx,p}]$ has a fixed point, i.e. its conjugacy class contains a 1-cycle. This will occur if and only if $\bx\in \eta_C(\calV_{F,C}(\F_p))$ for some conjugacy class $C$ containing a 1-cycle. Finally, we want to normalize by $|\Aut(W_C)|^{-1}$ to achieve the equality.  
\end{proof}
\begin{remark}
    Let us remark on the advantages of the above decomposition. After applying the polynomial sieve with the above weight function, we will end up at the sum: 
    \begin{equation}
        \sum_{\bx\in \F_p^n} w_F(p,\bx) e_p(\gamma \cdot \bx). 
    \end{equation}
    In \cite{BPW25x}, we use that $w_F^{BPW}(p,\bx) = \#\{y\in \F_p: F(y,\bx_p)=0\} - 1$, so for $\gamma\neq  0\bmod p$, we have that after Poisson summation, bounding $N(F,B)$ reduces to the problem of understanding 
    \begin{equation}
        \sum_{\substack{\bx \in \F_p^n  \\ \exists y \in \F_p:F(y,\bx)=0}} e_p(\gamma\cdot \bx), 
    \end{equation}
    which is a family of exponential sums to which the stratification theorems of Katz and Laumon \cite{KatLau85} apply. However, if we expand naively $w_F(p,\bx)$ as chosen above, we have that for $\gamma\neq 0 \bmod p$,
    \begin{equation}
        \sum_{\bx\in \F_p^{n}} w_F(p,\bx) e_p(\gamma\cdot \bx) = \sum_{\bx\in \F_p^n} \mathbf{1}_{\exists y \in \F_p: F(y,\bx_p)=0} e_p(\gamma\cdot \bx).
    \end{equation}
    (Since $\gamma\neq 0\bmod p$, the contribution from the exponential sum with $s(p)$ is zero).
    It is not immediately clear that a stratification theorem can be applied to the above sum. 

    However, after applying Proposition \ref{prop: decomposition of the weight}, we can see that it will suffice to understand exponential sums of the form 
    \begin{equation}
        \sum_{\bx\in \F_p^n} |\eta_C^{-1}(\bx)| e_p(\gamma\cdot \bx) = \sum_{(\bx,\alpha) \in \calV_{F,C}(\F_p)} e_p(\gamma\cdot \bx).
    \end{equation}
    when $\gamma\neq 0 \bmod p$. We are now again in the situation where $\calV_{F,C}$ is an affine scheme and we have a finite morphism $\eta_C: \calV_{F,C}\rightarrow \A^n$. Thus, we can again apply the theorems of Katz and Laumon \cite{KatLau85} in this situation. 
    
\end{remark}

\subsection{Construction of the correction factor}
Next, we will construct the correction factor $s(p):\scrP\rightarrow \R$ in terms of these twisted Vieta varieties.

\begin{defn}
    Let $p$ be a prime such that $\mathcal{U}_{\F_p}$ is non-empty, more concretely the discriminant polynomial $\disc(F(Y, \mathbf{X}))$ does not vanish modulo $p$. We define 
    \[
    s_C(p) = \text{the number of irreducible components of $\mathcal{V}_{F, C}$ over } \bar{\F}_p \text{ which are defined over } \F_p.
    \]
    If $p$ is a prime such that $\disc(F(Y, \mathbf{X})) \equiv 0 \bmod p$, then we set $s_C(p) = 0$.
\end{defn}
The following follows immediately from the Lang-Weil estimates
\begin{equation}\label{eq:Lang_Weil_sC(p)}
    \sum_{\bx_p \in \A^n(\F_p)} |\eta_C^{-1}(\bx_p)| = \#\mathcal{V}_{F, C}(\F_p) = s_{C}(p) p^n + O_{n,\deg F}(p^{n - 1/2})
\end{equation}

Now, let us define our candidate $s(p):\scrP\rightarrow \R$ for those primes $p$ where $\disc(F(Y,\bX))$ does not vanish. 
\begin{equation}\label{eq:def of s(p) from vieta}
    s(p):= \sum_{\substack{C\subset S_d \\ C\text{ has a 1-cycle}}} |\Aut(W_C)|^{-1} s_C(p).
\end{equation}
For those primes dividing $\disc(F(Y,\bX))$, we set $s(p)=0$. If and only if $C$ has a $1$-cycle and $\Frob_{\bx,p}\in C$ then $F(y,\bx)=0$ has a solution over $\F_p$. Thus, we see that for $p\nmid \disc(F(Y,\bX))$, we have that 
\begin{equation}\label{eq: number of x local with a solution and good error term}
    \#\{\bx_p\in \F_p^n: \exists y\in \F_p, F(y,\bx_p)=0\} = s(p)p^n + O_{n,\deg F}(p^{n-1/2}).
\end{equation}

\begin{remark}
In \cite{LSS20}, $s$-invariants are introduced. We will not attempt to formally define these invariants, as their definitions are complicated and not relevant for the remainder of this paper. Instead, we will use the following lemma as the defining feature of the $s$-invariant $s_{f,\eta}(p)$: 

\begin{lemma}[{\cite[Proposition 3.13]{LSS20}}]\label{lem:splitting_densities}
    Let $f:Y\rightarrow X$ be a morphism of schemes of finite type over $\Q$ and $Y$ integral. Let $f:\mathcal{Y}\rightarrow\mathcal{X}$ be a model over $\Z$. Let $n = \dim X$ and $\eta$ denote the generic point of $X$. Then as $p\rightarrow\infty$,
    \begin{equation}
        \#\{x\in \mathcal{X}(\F_p): f^{-1}(x) \textrm{ is split}\} = s_{f,\eta}(p) \cdot \#\mathcal{X}(\F_p) + O_f(p^{n-1/2}),
    \end{equation}
    where the final error depends on the choice of the model. 
    
\end{lemma}
Hence, this tells us that if $Y = \{F(Y,\bX)=0\}$ is our variety defined by $F(Y,\bX)$, and $f:Y\rightarrow \A^n$ sends $(y,\bx)\mapsto \bx$, we have that 
\begin{equation}
    s(p) = s_{f,\eta}(p) + O_f(p^{-1/2}).
\end{equation}
This tells us that our definition of $s(p)$ given by \eqref{eq:def of s(p) from vieta} essentially reconstructs the $s$-invariant defined by \cite{LSS20}. Since both $s(p)$ and $s_{f,\eta}(p)$ are frobenian (as shown in Lemma \ref{lem:sC(p)_is_frobenian}), these two functions are equal up to a finite set of primes.
\end{remark}

If we make further assumptions on $F(Y,\bX)$, we can achieve a quantitative bound for the number of primes with $s(p)<1$. 
\begin{lemma}\label{lem: uniform lower bound for s(p)<1}
    Let $\Omega_F$ denote the Galois closure of $F(Y,\bX)$ over $\Q(\bX)$. Let $k = \Omega_F\cap \overline{\Q}$. Let $p$ be a prime not dividing $\disc(F(Y,\bX))\in \Z[\bX]$ and $p\gg_{n,\deg F} 1$ satisfying that $p$ splits in $k$, then $s(p)<1$. Define $\calP := \{p\in \scrP: s(p)<1\}.$

    Hence, we have that for $P\gg_{n,\deg F,k} 1$, 
    \begin{equation}
        \calP\cap [P,2P]  \gg_{n,\deg F,k} \frac{P}{\log P} + \log \|F\|/\log\log \|F\|.
    \end{equation}
\end{lemma}

\begin{proof}[Proof of Lemma \ref{lem: uniform lower bound for s(p)<1}]
    By definition of $k=\Omega_F\cap \overline{\Q}$, we have that by Lemma \ref{lem:components_Vieta_variety}, the number of irreducible components of $\calV_F$ over $k$ is equal to the number of irreducible components of $\calV_F$ over $\overline{\Q}$. Further, if $p$ splits in $k$, then this is also given by the number of irreducible components of $(\calV_F)_{\F_p}$. 

    Now, we recall that
    \begin{multline}
        \#\{\bx_p\in \F_p^n:\exists y \in \F_p, F(y,\bx_p)=0\} = s(p) p^n + O_{n,\deg F}(p^{n-1/2})\\
        \leq \#\{(y,\bx_p)\in \F_p^{n+1}: F(y,\bx)=0\} - (d-1)\#\{\bx_p\in \F_p^n: \Frob_{\bx,p}= 1\}.
    \end{multline}
    Then by definition of $\calV_F$ and Lemma \ref{lem: vieta variety and frobenius element}, 
    \begin{equation}
        \#\{\bx_p\in \F_p^n: \Frob_{\bx,p}=1\} = \#\{\bx_p\in \calU(\F_p):\Frob_{\bx,p}=1\} = \frac{\#\calV_F(\F_p)}{d!} \geq  \frac{p^n}{d!} + O_{n,d}(p^{n-1/2}).
    \end{equation}
    Since $F(Y,\bX)$ is absolutely irreducible, we know that for $p\nmid \disc(F(Y,\bX))$, we have that 
    \begin{equation}
        \#\{(y,\bx_p)\in \F_p^{n+1}: F(y,\bx)=0\} = p^n + O_{n,d}(p^{n-1/2}).
    \end{equation}
    Together, these bounds tell us that for such primes $p$, 
    \begin{equation}
        s(p) \leq  1 - \frac{d-1}{d!} + O_{n,d}(p^{-1/2}).
    \end{equation}
    For $p\gg_{n,d}1$, this completes the claim. 

   Finally, we can bound: 
    \begin{equation}
        \calP\cap [P,2P] \geq \#\{p \in [P,2P]: p\text{ splits in }k\}  - \#\{p\mid \disc(F(Y,\bX))\} \gg_{n,\deg F, k} \frac{P}{\log P} + \log \|F\|/\log\log \|F\|.
    \end{equation}
    This last part follows from the fact that the number of primes dividing $\disc(F(Y,\bX))$ is bounded by $\log\|F\|/\log\log\|F\|.$
\end{proof}

Finally, let us show that this choice of sieve weight function $s(p)$ satisfies the conditions \eqref{condition 1}, \eqref{condition 2}, \eqref{condition 3} set out in \S\ref{sec: poly sieve I}.

Condition \eqref{condition 1}: Since $s(p)\in [0,1]$, we have that $|w_F(p,\bx)|\leq 2$ for all pairs $(p,\bx)\in \mathscr{P}\times \Z^n$.

Condition \eqref{condition 2}: We claim that there exists a set of primes $\mathcal{P}'\subset \calP \subset \mathscr{P}$ where for any $\bx\in \Z^n\cap [-B,B]^n$ and $|\mathcal{P}'|\gg \log B$
\begin{equation}\label{eq:pointwise_upp_bound_s_invariant}
    \mathbf{1}_{\exists y\in \Z: F(y,\bx)=0} \ll \left(\frac{1}{|\calP'|} \sum_{p\in \calP'} w_F(p,\bx)\right)^2.
\end{equation}
If $\mathbf{1}_{\exists y\in \Z: F(y,\bx)=0}=0$ then this condition is satisfied by positivity. So, let us assume that we have chosen $\bx\in \Z^n$ such that $\exists y\in \Z: F(y,\bx)=0$. In this scenario, we know that 
\begin{equation}
    \mathbf{1}_{\exists y\in \F_p: F(y,\bx_p)=0}=1.
\end{equation}
So, let us recall
\begin{equation}
    \mathcal{P} := \{p\in \mathscr{P}: s(p) < 1\}.
\end{equation}
By Lemma \ref{lem: uniform lower bound for s(p)<1}, $\mathcal{P}$ is infinite.
Further, there exists some absolute constant $\delta_{\deg F}>0$ such that 
\begin{equation}\label{eq:lower_bound_on_s}
    p\in \mathcal{P} \implies s(p)<1-\delta_{\deg F}.
\end{equation}
Indeed, one can take $\delta_F = \frac{1}{(\deg F)!}$. 

With this in mind, we can see that for $\bx$ such that $\exists y\in \Z: F(y,\bx)=0$ and $p\in \mathcal{P}$ such that $p\nmid \disc(F(Y,\bx))$, we have that 
\begin{equation}
    w_F(p,\bx) = 1 - s(p) \geq \delta_{\deg F} >0.
\end{equation}
Hence, it is true that for any subset $\calP'\subset \calP$ such that $|\calP'|\gg \log B$, since $|s(p)|\leq 1$, 
\begin{equation}
    \frac{1}{|\calP'|^2}\left( \sum_{\substack{p\in \calP'\\ p\nmid \disc (F(Y,\bx))}} w_F(p,\bx) + O(\log B/\log\log B)\right)^2 \gg \delta_{\deg F}^2 \gg 1
\end{equation}
and \eqref{eq:pointwise_upp_bound_s_invariant} holds, and hence Condition \eqref{condition 2} is satisfied.\\

Finally, let us discuss Condition \eqref{condition 3} in this context -- we repeat for emphasis that this condition is not necessary for the upper bound in the sieve, but perhaps gives indication that the sieve has a chance of giving a nontrivial upper bound. 

Condition \eqref{condition 3}: Let us assume that $\bx$ satisfies that there does not exist $y\in \Z$ such that $F(y,\bx)=0$. Then 
\begin{equation}
    \sum_{p\in \mathcal{P}}w_F(p,\bx) = \sum_{p\in \mathcal{P}} \left(\mathbf{1}_{\exists y \in \F_p, F(y,\bx_p)=0} - s(p)\right) + O_F(1).
\end{equation}
Let $G_\bx$ denote the Galois group of the splitting field of $F(Y,\bx).$ Then by the Chebotarev density theorem, we know that 
\begin{equation}
    \sum_{p\in \calP} \mathbf{1}_{\exists y\in \F_p: F(y,\bx_p)} =(1+o_\bx(1)) \frac{|\{g\in G_\bx: g \text{ has a fixed point}\}|}{|G_\bx|}\cdot |\calP|.
\end{equation}
On the other hand, if $G$ denotes the Galois group of $F(Y,\bX)$ over $\Q(\bX)$, then 
\begin{equation}
    \sum_{p\in \calP} s(p) =(1+o(1))\frac{|\{g\in G: g\text{ has a fixed point}\}|}{|G|}\cdot |\calP|.
\end{equation}
By \cite[Theorem 2.1]{Coh81}, for all but $O_F(B^{n-1/2})$ points $\bx\in \Z^n\cap [-B,B]^n$, the Galois group $G_\bx\cong G$. Thus, the above two asymptotics give us that for all but $O_F(B^{n-1/2})$ points $\bx\in \Z^n\cap [-B,B]^n$, we have that 
\begin{equation}
    \sum_{p\in \calP} w_F(p,\bx) = o_\bx(|\calP|).
\end{equation}
Of course, this bound is not uniform in $\bx$ and only subtly uses that there does not exist $y\in \Z$ such that $F(y,\bx)=0$ (in that if there did exist such a $y$, then surely $G_x \not\cong G$); it does, however, give some indication that this choice of $w_F(p,\bx)$ is not atrocious. 

\subsection{Properties of the $s(p)$ function}

The last goal of this section is the following lemma.
\begin{lemma}\label{lem:sC(p)_is_frobenian}
    Fix a conjugacy class $C$. The function $p \to s_C(p)$ is a Frobenian function. Further, it is a Frobenian function for a Galois extension $K/\Q$ such that $\disc(K)\ll \|F\|^{O_{\deg F}(1)}.$
\end{lemma}

While this lemma is never used directly in the proof, it is an important fact about $s_C(p)$ that motivates how we proceed. Further, the construction of the stratification in Proposition \ref{prop:components_Vieta_varieties_families} is used in later lemmas. 
Before starting the proof of Lemma \ref{lem:sC(p)_is_frobenian}, we need to further study $\calV_F$. We will consider the following general set-up. Let $n, m \geq 0$ and consider a polynomial $F(Y, \bX, \bZ) \in \Z[Y, X_1, \dots, X_n, Z_1, \dots, Z_m]$ of degree $d$ in $Y$. We assume that $F$ is absolutely irreducible and defines a separable extension $K := \Q(\bX, \bZ)[Y]/F(Y, \bX, \bZ)$ of $\Q(\bX, \bZ)$. We let $\Delta_{F}(\bX,\bZ) \in \Z[\bX, \bZ]$ be the discriminant of $F$, we have $\Delta_F(\bX,\bZ) \neq 0$ by the assumption of separability. We denote the projection $\pi_{\bZ}:\A^{n + m} \to \A^m$ which sends $(\bx,\bz)\rightarrow \bz$. Let $G \subset S_d$ be the Galois group of the Galois closure of extension $\overline{\Q}(\bX, \bZ)[Y]/F(Y, \bX, \bZ)$.

Consider the open subscheme $\mathcal{U}_F := \{(\bx, \bz): \Delta_F(\bx, \bz) \neq 0 \} \subset \A_{\Z}^{n + m}$. Let $\mathcal{V}_F^{sm} \subset \mathcal{V}_F\subset \A^{n+m}_{\Z}$ be the maximal open subscheme such that the map $\pi_{\bZ}\mid_{\calV_F^{sm}}:\mathcal{V}_F^{sm} \to \A^m_{\Z}$ is smooth.

\begin{prop}\label{prop:components_Vieta_varieties_families}
    There is a stratification of $\A^m_{\Z} = \bigsqcup_{i = 0}^k \mathcal{Y}_i$ where the $\mathcal{Y}_i$ are locally closed subschemes and $\mathcal{Y}_0 \subset \mathcal{U}_F$ is a dense open.
    For each $i$ there exists a finite \'etale cover $\mathcal{C}_i \to \mathcal{Y}_i$ equipped with a $S_d$-action such that $\mathcal{V}_F^{\mathrm{sm}} \times_{\A^m_{\Z}} \mathcal{Y}_i \to \mathcal{Y}_i$ factors in a $S_d$-equivariant way through $\mathcal{C}_i \to \mathcal{Y}_i$ and each fiber of $\mathcal{V}_F^{\mathrm{sm}} \times_{\A^n_{\Z}} \mathcal{Y}_i \to \mathcal{C}_i$ is geometrically irreducible. 
\end{prop}
\begin{proof}
    This is a consequence of the main results of \cite{Romagny11}:
    Romagny defines \cite[Def.~2.1.1]{Romagny11} a sheaf $\mathcal{F} :=\mathrm{Irr}(\mathcal{V}_F^{\mathrm{sm}} /\A^n_F)$ on the \'etale site of $\A^n_{\Z}$ such that for each separably closed field $\Omega$ and point $\bz \in \A^n(\Omega)$ the stalk $\mathcal{F}_{\bz}$ is given by the set of irreducible components of multiplicity $1$ in $\mathcal{V}_F^{\mathrm{sm}} \times_{\A^m_{\Z}} \{\bz\}$. Note that $\mathcal{V}_F^{\mathrm{sm}} \to \A^m_{\Z}$ is smooth by definition so every irreducible component has multiplicity one.

    There is a map $\mathcal{V}_F^{\mathrm{sm}}  \to \mathcal{F}$ sending a point to the irreducible component containing it, see \cite[Lem.~2.2.1, Thm.~2.5.2(iii)]{Romagny11}. We note that the definition is functorial with respect to isomorphisms, so the $S_d$-action on $\mathcal{V}_F$ induces a $S_d$-action on $\mathcal{F}$ making the map $\mathcal{V}_F^{\mathrm{sm}}  \to \mathcal{F}$ equivariant under $S_d$. 
    
    By \cite[Lem.~3.12]{LSS20} there exists a dense open subscheme $\mathcal{Y}_0 \subseteq \A^m$ over which $\mathcal{F}$ is represented by a finite \'etale scheme $\mathcal{C}_0 \to \mathcal{Y}_0$. By applying the same lemma iteratively to the complement of the open dense subscheme we find the desired stratification.
\end{proof}

Note that if $m = 0$ then $\mathcal{Y}_0 \subset \Spec \Z$ is a dense open and is thus equal to $\Spec \Z[S^{-1}]$ for a finite set of primes $S$. A finite \'etale cover of $\Spec \Z[S^{-1}]$ is always of the form $\coprod_i \Spec \mathcal{O}_{K_i}[S^{-1}]$ where $K_i/\Q$ are finite extensions unramified outside of $S$. The following lemma utilizes this fact to create a finite field extension $K/\Q$ and applies Proposition \ref{prop:components_Vieta_varieties_families} in a universal family to derive an upper bound on $\disc(K)$. 

\begin{lemma}\label{lem:uniformity_on_geometric_components_of_Vieta}
    If $m = 0$ then there exists an integer $D \ll \|F\|^{O_{\deg F}(1)}$, a finite field extension $K/\Q$ unramified outside of the primes dividing $D$, an integer $k \leq d!$, an action of $S_d$ on $K^k$ and an $S_d$-equivariant map $(\mathcal{V}_F^{\mathrm{sm}})_{\Z[D^{-1}]} \to (\Spec \mathcal{O}_K[D^{-1}])^k$ such that each fiber is geometrically irreducible.
\end{lemma}

\begin{proof}
    By the above we need to check the following claims. The first claim is that the finite extensions $K_i/\Q$ are all isomorphic. This is because the $S_d$ action on $\mathcal{V}_F^{\mathrm{sm}}$ is transitive on geometrically irreducible components so it leads to isomorphisms between the extensions $K_i/\Q$. The claim that $k \leq d!$ follows from the fact that $(\mathcal{V}_F^{\mathrm{sm}})_{\overline{\Q}}$ has at most $d!$ components by Lemma \ref{lem:components_Vieta_variety}.

    The last claim is the upper bound on $D = \prod_{p \in S} p$. To do this we apply Proposition \ref{prop:components_Vieta_varieties_families} to the universal family of all polynomials $F$ of a given degree. Let $m$ be the number of coefficients in such a universal polynomial, in other words, $\A^m$ is the parameter space for this universal family. Let $\mathcal{Y}_i$ be the stratum which contains the particular $F$ we are considering and $\overline{\mathcal{Y}}_i$ be its closure. The polynomial then defines a $\Z$-point of $\mathcal{P} \in \overline{\mathcal{Y}}_i(\Z)$ and $D$ is the support of $\mathcal{P} \cap \overline{\mathcal{Y}}_i \setminus \mathcal{Y}_i$.
    
    Let $G \in \Z[\bZ]$ be a polynomial vanishing on $\overline{\mathcal{Y}}_i \setminus \mathcal{Y}_i$ but not on $\mathcal{Y}_i$. We may then take $D$ to be equal to the radical of $G$ evaluated at the coefficients of $F$. We have $D = O_G(\| F\|^{\deg G})$. But $G$ only depends on the universal family we are considering so $\deg G = O_{\deg F}(1)$.
\end{proof}

Now, we are equipped to prove Lemma \ref{lem:sC(p)_is_frobenian}. 
\begin{proof}[Proof of Lemma \ref{lem:sC(p)_is_frobenian}]
Note that there is a natural action of $S_d$ of $\mathcal{V}_{F}$ given by the formula 

\[
S_d \times \calV_F \to \calV_F: (\sigma, (\bx, \bz)) \to (\bx, \sigma(\bz)), \text{ with } \sigma(z)_i = z_{\sigma^{-1}(i)},
\]
and that this action is defined over $\Z$. The induced action of $S_d$ on $(\mathcal{V}_F)_{\bar{\F}_p}$ will commutes with the Galois action.

Choose $\sigma \in C$ a representative of the conjugacy class. We first claim that there exists an isomorphism $\Theta: (\calV_{F,C})_{\bar{\F}_p} \rightarrow (\calV_F)_{\bar{\F}_p}$ such that 
    \begin{equation}\label{eq:sC(p) frobenian claim 1}
        \Frob_{\calV_F,p}(\Theta(\bx,\alpha)) = \sigma\cdot \Theta(\Frob_{\calV_{F,C},p}((\bx,\alpha))),
    \end{equation}
    where $\sigma$ acts on $(\calV_F)_{\bar{\F}_p}$ via a permutation on the variables $\bz\in \A^d$ (where we use the notational convention of $(\bx,\bz) \in \calV_F \subset \A^{n+d}$). 

Let $(d_1,\dots,d_k)$ be the unordered tuple associated to element $\sigma\in C$, i.e. $\sigma$ is a product of disjoint cycles of length $d_i$. Recall that $W_C = \prod_i \F_{p^{d_i}}$ by definition.
     Let $\Frob_{W_C,p}$ denote the Frobenius action on $W_C$. We will then use the following isomorphism $\theta: W_C \otimes_{\F_p} \bar{\F}_p \cong \bar{\F}_p^d:$
    \[
    (\alpha_i)_{i = 1,\dots, k} \otimes f \to \left(\alpha_1 , \Frob_{W_C,p}(\alpha_1) , \dots, \Frob_{W_C,p}^{d_1 - 1}(\alpha_1), \alpha_2, \dots, \Frob_{W_C,p}^{d_{k} - 1}(\alpha_k)\right) \cdot f.
    \].

    Consider the action of Frobenius on $W_C \otimes_{\F_p} \bar{\F}_p$ by only acting on the second tensor factor; we denote this action as $1\otimes\Frob_p$. By construction we have for all $j = 1,\dots, d$ that
    \[
    \theta((1\otimes\Frob_p)(\alpha \otimes f))_j  = \theta(\alpha)_j \cdot \Frob_p(f) = \Frob_p(\theta(\alpha \otimes f)_{\sigma^{-1}(j)}).
    \]
    In other words, the Frobenius action of $1\otimes \Frob_p$ on $W_C\otimes\overline{\F}_p$ corresponds to the action of Frobenius on $\overline{\F}_p^d$ composed with the action of $\sigma^{-1}$ on the vector.
    We may then consider the isomorphism $(\mathcal{V}_{F, C})_{\bar{\F}_p} \cong (\mathcal{V}_{F})_{\bar{\F}_p}$ given on coordinates as
    \[
    (\bx, \alpha) \to (\bx, \theta(\alpha)).
    \]
    This isomorphism then satisfies \eqref{eq:sC(p) frobenian claim 1} (as it follows from the same property holding for $\theta$).\\ 

    Let $D, K, k$ and $f: (\calV_F)_{\Z[D^{-1}]}^{\mathrm{sm}} \to  \{1, \dots, k \} \times (\Spec \mathcal{O}_{K}[D^{-1}])$ be as in Lemma \ref{lem:uniformity_on_geometric_components_of_Vieta}. In particular $f$ is $S_d$-equivariant and has geometrically irreducible fibers. This map, in turn, induces a map 
    $$(\calV_{F})_{\bar{\F}_p}\rightarrow \{1,\dots,k\}\times (\Spec \mathcal{O}_{K}[D^{-1}]).$$
    
     Let $\sigma\in C$ be a representative of the conjugacy class. By \eqref{eq:sC(p) frobenian claim 1}, there exists an isomorphism $\Theta:(\calV_{F,C})_{\overline{\F}_p}\rightarrow (\calV_F)_{\overline{\F}_p}$ where Frobenius action on $\calV_{\overline{\F}_p}$ is equivalent to the Frobenius action on $(\calV_{F,C})_{\overline{\F}_p}$ multiplied by $\sigma$. After composing $(\calV_{F,C})_{\bar{\F}_p} \rightarrow (\calV_{F})_{\bar{\F}_p} \rightarrow \{1,\dots,k\}\times (\Spec \mathcal{O}_{K}[D^{-1}])_{\bar{\F}_p}$, we see that the action of Frobenius on the components of $(\calV_{F,C})_{\overline{\F}_p}$ is given by $\sigma \times \Frob_{K,p}$ on $\{1,\dots,k\}\times (\Spec \mathcal{O}_{K}[D^{-1}])_{\bar{\F}_p}$ (here, we view $\sigma\in S_d$ as a permutation and $\Frob_{K,p}$ denotes the Artin symbol $((K/\Q),p)$). In particular, this action only depends on $\sigma$ and the number field $K/\Q$. 

     Recall that $s_C(p)$ is given by the number of irreducible components of $(\calV_{F,C})_{\bar{\F}_p}$ fixed under the action of Frobenius. Thus, we can conclude that $s_C(p)$ only depends on the splitting type of $p$ in the extension $K/\Q$ and hence $s_C(p)$ is Frobenian.

    The claim about the discriminant follows as $K$ is unramified outside the primes dividing $D \ll ||F||^{O_{\deg F}(1)}$ and its degree is the number of components of $(\mathcal{V}_F)_{\overline{\Q}}$ divided by $k$, which is $\leq  d!$ by Lemma \ref{lem:components_Vieta_variety}.
\end{proof}
\begin{remark}
    The careful reader may have noted that the above proof shows that $\mathcal{V}_{F, C}$ is the Galois twist of $(V_{F})_{\bar{\F}_p}$ by a cocycle $\Gal(\bar{\F}_p/\F_p) \to S_d$ which sends Frobenius to $\sigma \in C$. 
    
    By the general theory of Galois descent we could have used this property to define $\mathcal{V}_{F, C}$. We have instead decided to work with explicit equations for concreteness.
\end{remark}

\subsection{Modifications for $e$-factors}
We again start with the simple observation that for any prime $p>d$ and $\bx\in \Z^n$, 
\begin{equation}
    \mathbf{1}_{\exists g(y)\in \Z[y], \deg g= e, g(y)\mid F(y,\bx)} \leq  \mathbf{1}_{\exists g(y)\in \F_p[y], \deg g= e, g(y)\mid F(y,\bx)}.
\end{equation}
We want to again construct an appropriate correction factor 
\begin{equation}
    s_e(p): \scrP\rightarrow \R,
\end{equation}
such that the weight function
\begin{equation}
    w_{F,e}(p,\bx) =\mathbf{1}_{\exists g(y)\in \F_p[y], \deg g= e, g(y)\mid F(y,\bx)} - s_e(p)
\end{equation}
satisfies conditions \eqref{condition 1}, \eqref{condition 2}, and \eqref{condition 3}.

Unsurprisingly, we have that 
\begin{equation}
    \rho_e(p) = \mathbf{1}_{\exists g(y)\in \F_p[y], \deg g= e, g(y)\mid F(y,\bx)}
\end{equation}
is Frobenian function for the splitting field of $F(Y,\bx)$ over $G$. Indeed, this condition is precisely whether $\Frob_p$, viewed as an element in $S_{d}$, fixes a set of $e$ elements $E\subset \{1,\dots,d\}$.  

We can again decompose the weight function $w_{F,e}(p,\bx)$. 
\begin{lemma}
Let $\bx\in \calU(\Z)$. Then for any prime $p$ not dividing $\disc(F(Y,\bx))$, we have that 
\begin{equation}
    \mathbf{1}_{\exists g(y)\in \F_p[y], \deg g= e, g(y)\mid F(y,\bx)} = \sum_{\substack{C\subset S_d \\ \exists E\subset \{1,\dots,d\}, |E|=e \\ C \text{ fixes } E}} |\Aut(W_C)|^{-1} |\eta_C^{-1}(\bx_p)|.
\end{equation}
\end{lemma}
\begin{proof}
    By Proposition \ref{prop: existence of twisted variety}, we know that $[\Frob_{\bx,p}]$ will fix a set of $e$ elements $E$ if and only if $\bx_p \in \eta_C(\calV_{F,C}(\F_p))$ where the conjugacy class $C$ fixes $E$. 
\end{proof}

Finally, we construct our correction factor: for primes not dividing $\disc(F(Y,\bX))$ and $p>e$, define
\begin{equation}
    s_e(p): = \sum_{\substack{C\subset S_d \\ \exists E\subset \{1,\dots,d\}, |E|=e \\ C \text{ fixes } E}} |\Aut(W_C)|^{-1} s_{C}(p).
\end{equation}
Otherwise, we define $s_e(p)=0$. Define: 
\begin{equation}
    \calP_e := \{p\in \scrP: s_e(p)<1\}.
\end{equation}
To apply the sieve, we want to lower bound the number of primes in $\calP_e\cap [P,2P]$. 

\begin{lemma}
    Let $\Omega_F$ denote the Galois closure of $F(Y,\bX)$ over $\Q(\bX)$. Let $e<d=\deg_Y F.$ Let $k= \Omega_F\cap \overline{\Q}$.
    Let $G = \Gal(\Omega_F/k) \subset S_d$ be the Galois group of $F$ over $\overline{\Q}$. Assume that there exists $\sigma \in G$ such that $\sigma$ fixes no subset $E \subset \{1, \dots, d\}$ of size $e$.
    If $p$ splits in $k$, then $s_e(p) < 1$.
    
    Hence, we have that $P\gg_{n,\deg F, k} 1$, 
    \begin{equation}
        \calP_e\cap [P,2P] \gg_{F, k}\frac{P}{\log P} + \log \|F\|/\log\log \|F\|.
    \end{equation}
\end{lemma}
\begin{proof}
     By definition of $k=\Omega_F\cap \overline{\Q}$, we have that by Lemma \ref{lem:components_Vieta_variety}, the number of irreducible components of $\calV_F$ over $k$ is equal to the number of irreducible components of $\calV_F$ over $\overline{\Q}$. Further, if $p$ splits in $k$, then this is also given by the number of irreducible components of $(\calV_F)_{\F_p}$. Moreover $G \subset S_d$ can be identified with the stabilizer of a component $Z \subset (\calV_F)_{\F_p}$.

    Let $C$ be the conjugacy class of $\sigma$, this fixes no subset $E \subset \{1, \dots, d\}$ of size $e$ by assumption. So by the definition of the Frobenius element $\Frob_{\mathbf{x}_p, p}$ we have
    \begin{multline}
        \#\{\bx_p\in \F_p^n:\exists g \in \F_p[y], \deg g = e, g(y) \mid F(y,\bx_p)=0\} = s_e(p) p^n + O_{n,\deg F}(p^{n-1/2})\\
        \leq \#\{\bx_p\in \F_p^n\} - \#\{\bx_p\in \F_p^n:\Frob_{\mathbf{x}_p, p} = C\}
    \end{multline}

    Let $Z_C \subset (\calV_{F,C})_{\overline{\F}_p}$ be the image of $Z$ under the isomorphism $\Theta$ of \eqref{eq:sC(p) frobenian claim 1}. The equation and the fact that $\sigma \in G$ preserves the component $Z$ implies that $Z_C$ is an absolutely irreducible component defined over $\F_p$.

    Then by definition of $\calV_{F,C}(\F_p)$, Proposition \ref{prop: existence of twisted variety} and Lemma \ref{lem: twisted varieties give Frobenian functions} we get
    \begin{multline}
        \#\{\bx_p\in \F_p^n: \Frob_{\bx_p,p}=C\} = \#\{\bx_p\in \calU(\F_p):\Frob_{\bx_p,p}=C\} = \frac{\#\calV_{F,C}(\F_p)}{|\Aut(W_{C})|}\\  \geq  \frac{\#Z_C(\F_p)}{d!} = \frac{p^n}{d!} + O_{n,d}(p^{n-1/2}),
    \end{multline}
    where in the last inequality we use that $Z_C$ is absolutely irreducible and that $|\Aut(W_C)| \leq d!$.

    These bounds and the fact that $\#\{\bx_p\in \F_p^n\} = p^n$ tell us that for such primes $p$, 
    \begin{equation}
        s_e(p) \leq  1 - \frac{1}{d!} + O_{n,d}(p^{-1/2}).
    \end{equation}
    For $p\gg_{n,d}1$, this completes the claim. 

   Finally, we can bound: 
    \begin{equation}
        \calP_e\cap [P,2P] \geq \#\{p \in [P,2P]: p\text{ splits in }k\}  - \#\{p\mid \disc(F(Y,\bX))\} \gg_{n,\deg F, k} \frac{P}{\log P} + \log \|F\|/\log\log \|F\|.
    \end{equation}
    This last part follows from the fact that the number of primes dividing $\disc(F(Y,\bX))$ is bounded by $\log\|F\|/\log\log\|F\|.$
    
\end{proof}

\section{A Galois-group-dependent sieve and applying the stratification theorem}\label{sec: poly sieve II}
Now that we have established our proposed sieve weights, we can formally state our new polynomial sieve. Recall that 
\begin{equation}
    w_F(p,\bx) = \begin{cases}\mathbf{1}_{\exists y\in \F_p: F(y,\bx_p)=0} - s(p), & p\nmid \disc(F(Y,\bx)),\\
    -s(p), & p\mid \disc(F(Y,\bx)).
    \end{cases}
\end{equation}
where $s(p)$ is defined in \eqref{eq:def of s(p) from vieta}.

\begin{lemma}\label{lem: polynomial sieve}
    Consider the absolutely irreducible polynomial $F(Y,\bX)\in \Z[Y,\bX]$; let $a_{0}(\bX)$ denote its constant coefficient as a polynomial in $Y$. Let $B\geq 1$ and define a smooth weight $W$ supported in $[-2B,2B]^n$ that is $\equiv 1$ on $[-B,B]^n$. Let $P=B^\kappa$ for some $0<\kappa \leq 1$ and $\calP = [P,2P]\cap \{p\in \mathscr{P}: s(p)<1\}.$ Assume that $|\calP|\gg \log B$.
    Then, 
    \begin{equation}
        N(F,B) \ll \sum_{a_{0}(\bx)=0} W(\bx) + \frac{1}{|\calP|}\sum_{\bx}W(\bx) + \frac{1}{|\calP|^2}\sum_{p\neq q\in \calP}\left|\sum_{\bx} W(\bx)w_F(p,\bx) w_F(q,\bx)\right|
    \end{equation}
    
\end{lemma}
\begin{proof}
    We first quickly observe that by definition of $W$, we have that 
    \begin{equation}
        N(F,B) \leq \sum_{\substack{\exists y \in \Z,F(y,\bx)=0}} W(\bx)=: \mathcal{S}(F,B). 
    \end{equation}
    We can then expand $\mathcal{S}(F,B)$ by whether $a_0(\bx)=0$ (as then $y=0$ is a guaranteed solution of the equation $F(y,\bx)=0$):
    \begin{equation}
        \mathcal{S}(F,B) = \sum_{a_0(\bx)=0}W(\bx) + \sum_{\substack{a_0(\bx)\neq 0\\ \exists y\in \Z, F(y,\bx)=0}}W(\bx).
    \end{equation}
    By Condition \eqref{condition 2}, we know that for this choice of primes $\mathcal{P}$, if $|\mathcal{P}|\gg \log B$, then \eqref{eq:pointwise_upp_bound_s_invariant} holds. Hence,  
    \begin{equation}
       \sum_{\substack{a_{0}(\bx)\neq 0\\ \exists y\in \Z, F(y,\bx)=0}} W(\bx) \ll_{n,\deg F} \sum_{a_{0}(\bx)\neq 0} W(\bx) \left(\frac{1}{|\calP|} \sum_{p\in \calP} w_F(p,\bx)\right)^2 . 
    \end{equation}
    Since the summand above is positive, we can remove the condition that $a_{0}(\bx)\neq 0$ above. 
    Expanding out the square, we have that this is bounded by 
    \begin{equation}
        \frac{1}{|\calP|^2}\sum_{p,q\in \calP} \sum_{\bx}W(\bx) w_F(p,\bx)w_F(q,\bx).
    \end{equation}
    Finally, we apply Condition \eqref{condition 1} when $p=q$ to say that the above expression is upper bounded by 
    \begin{equation}
        \ll \frac{1}{|\calP|}\sum_{\bx} W(\bx) + \frac{1}{|\calP|^2}\sum_{p\neq q\in \calP} \left|\sum_{\bx} W(\bx) w_F(p,\bx) w_F(q,\bx)\right|. 
    \end{equation}
    This completes the proof of the lemma. 
\end{proof}

The trivial bound tells us that since $a_{0}(\bX)$ is a nontrivial polynomial, and if $|W(\bx)|\ll 1$ for all $\bx$, then
    \begin{equation}
        \sum_{a_{0}(\bx)=0} W(\bx) \ll_{n,\deg F} B^{n-1}.
    \end{equation}
So, we achieve the following corollary of the lemma. 
\begin{corollary}\label{cor: polynomial sieve with trivial terms evaluated}
    Let $F(Y,\bX)\in \Z[Y,\bX]$ be an absolutely irreducible polynomial. Let $B\geq 1$ and define a smooth weight $W$ supported in $[-2B,2B]^n$ that is $\equiv 1$ on $[-B,B]^n$ and $|W|\ll 1$. Let $P = B^\kappa$ for some $0<\kappa\leq 1$. Take $\calP = [P,2P]\cap \{p\in \mathscr{P}:s(p)<1\}$ and assume that $|\calP|\gg \log B$. Then, 
    \begin{equation}
        N(F,B) \ll B^{n-1} + \frac{B^n}{|\calP|} + \frac{1}{|\calP|^2} \sum_{p\neq q\in \calP} \left|\sum_{\bx} W(\bx) w_F(p,\bx)w_F(q,\bx)\right|.
    \end{equation}
\end{corollary}

Finally, by Lemma \ref{lem: uniform lower bound for s(p)<1} , we have the following corollary with the dependence on $F(Y,\bX)$ quantified. 

\begin{corollary}\label{cor: quantitative polynomial sieve}
    Let $F(Y,\bX)\in \Z[Y,\bX]$ be an absolutely irreducible polynomial. Let $B\geq 1$ and define a smooth weight $W$ supported in $[-2B,2B]^n$ that is $\equiv 1$ on $[-B,B]^n$ and $|W|\ll 1$. Let $P = B^\kappa$ for some $0<\kappa\leq 1$. Take $\calP = [P,2P]\cap \{p\in \mathscr{P}:s(p)<1\}$ and assume that $|\calP|\gg \log B$. Then, 
    \begin{equation}
        N(F,B) \ll_F B^{n-1} + \frac{B^n \log P}{P} + \frac{(\log P)^2}{P^2} \sum_{p\neq q\in \calP} \left|\sum_{\bx} W(\bx) w_F(p,\bx)w_F(q,\bx)\right|.
    \end{equation}
    Further, let $\Omega_F$ denote the Galois closure of $F(Y,\bX)$ over $\Q(\bX)$. If $\Omega_F \cap \overline{\Q} = k$, then 
    \begin{equation}
        N(F,B) \ll_{k,n,\deg F} (\log \|F\|+2)^2 \left(B^{n-1} + \frac{B^n \log P}{P} + \frac{(\log P)^2}{P^2} \sum_{p\neq q\in \calP} \left|\sum_{\bx} W(\bx) w_F(p,\bx)w_F(q,\bx)\right|\right).
    \end{equation}
\end{corollary}

To bound the main sieve term, we apply Poisson summation: for any fixed $p\neq q \in \calP$, 
\begin{equation}\label{eq: poisson summation}
    \sum_{\bx} W(\bx) w_F(p,\bx) w_F(q,\bx) = \frac{1}{(pq)^n}\sum_{\gamma\in \Z^n} \hat{W}(\gamma/pq) S(\gamma,pq), 
\end{equation}
where our exponential sum is defined as:
\begin{equation}
    S(\gamma,pq) = \sum_{\bx\in (\Z/pq)^n} w_F(p,\bx) w_F(q,\bx) e_{pq}(\gamma\cdot \bx).
\end{equation}
For a prime $p$, we use the notation that 
\begin{equation}
    S(\gamma,p) := \sum_{\bx\in \F_p^n} w_F(p,\bx) e_p(\gamma\cdot \bx).
\end{equation}
By the Chinese remainder theorem, we know  
\begin{equation}
    S(\gamma,pq) = S(\overline{q}\gamma,p) S(\overline{p}\gamma,q),
\end{equation}
where $\overline{q}$ (resp. $\overline{p}$) denotes the inverse of $q$ in $\F_p$ (resp. $p$ in $\F_q$). 

A standard bound on $\hat{W}(\gamma)$ (see for example \cite[Lemma 2.12(i)]{BPW25x}) allows us to bound the right hand side of \eqref{eq: poisson summation}: for a large $M>0$ to be determined later, set
\begin{equation}\label{eq: def T(p,q;B)}
    T(p,q;B) := \frac{B^n}{(pq)^n} \sum_{\gamma} \prod_{i=1}^n \left(1+\frac{|\gamma_i|B}{pq}\right)^{-M} |S(\overline{q}\gamma,p)||S(\overline{p}\gamma,q)|.
\end{equation}
Noticeably, by Corollary \ref{cor: polynomial sieve with trivial terms evaluated} and \eqref{eq: poisson summation}, 
\begin{equation}
    N(F,B) \ll B^{n-1}+\frac{B^n}{|\calP|} + \frac{1}{|\calP|^2} \sum_{p\neq q\in \calP} T(p,q;B).
\end{equation}

\begin{remark}
    To look for degree $e$ factors of $F(Y,\bX)$, we instead use the 
    weight function 
    \begin{equation}
        w_{F,e}(p,\bx) = \begin{cases}
            \mathbf{1}_{\exists g(y)\in \F_p[y], \deg g= e, g(y)\mid F(y,\bx)} - s_e(p), & p\nmid \disc(F(Y,\bx)), \\
            -s_e(p), & p\mid \disc(F(Y,\bx)).
        \end{cases}
    \end{equation}
There are no modifications needed in this case to the polynomial sieve and subsequent Poisson summation application. 
    
\end{remark}

\subsection{Introducing the stratification for exponential sums}
For now, fix a value of $p\neq q\in \calP$. We want to process the exponential sums $|S(\gamma,p)|$ further and then apply stratification theorems alluded to before. 

First, by Proposition \ref{prop: decomposition of the weight}, we can write that
\begin{multline}
    S(\gamma,p) = \sum_{\bx\in \F_p^n} w_F(p,\bx) e_p(\gamma\cdot \bx) = \sum_{\bx\in \calU(\F_p)}\mathbf{1}_{\exists y\in \F_p, F(Y,\bx)=0}\cdot e_p(\gamma\cdot \bx) - \sum_{\bx\in \F_p^n} s(p)e_p(\gamma\cdot \bx) \\ =  \sum_{\substack{C\subset S_d \\ C \textrm{ has a 1-cycle}}} \sum_{\bx\in \calU(\F_p)}|\Aut(W_C)|^{-1} |\eta_C^{-1}(\bx)|e_p(\gamma\cdot \bx) - s(p)p^n \mathbf{1}_{\gamma =0\in \F_p^n}.
\end{multline} 

\begin{remark}
In a similar manner, we have that 
\begin{multline}
     \sum_{\bx\in \F_p^n} w_{F,e}(p,\bx) e_p(\gamma\cdot \bx) =  \sum_{\substack{C\subset S_d \\ \exists E\subset \{1,\dots,d\}, |E|=e\\ C\text{ fixes }E}} \sum_{\bx\in \calU(\F_p)}|\Aut(W_C)|^{-1} |\eta_C^{-1}(\bx)|e_p(\gamma\cdot \bx) - s_C(p)p^n \mathbf{1}_{\gamma =0\in \F_p^n}.
\end{multline} 
\end{remark}

For each conjugacy class in $S_d$, let us define the exponential sum: 
\begin{equation}
    S_C(\gamma,p) := \sum_{\bx\in \F_p^n} |\eta_C^{-1}(\bx)| e_p(\gamma\cdot \bx) = \sum_{(\bx,\alpha) \in \calV_{F,C}(\F_p)} e_p(\gamma\cdot \bx).
\end{equation}
We have that for $\gamma\neq 0\in \F_p^n$,
\begin{equation}
    |S(\gamma,p)| \ll \sum_{\substack{C\subset S_d \\ C \textrm{ has a 1-cycle}}} |S_C(\gamma,p)|. 
\end{equation}
By \eqref{eq: number of x local with a solution and good error term}, if $\gamma = 0\in \F_p^n$, then independently we have that 
\begin{equation}
    |S(\gamma,p)| = \left|\sum_{\bx\in \F_p^n} \mathbf{1}_{\exists y\in \F_p: F(y,\bx)=0} - s(p)\right| = O_{n,\deg F}(p^{n-1/2}). 
\end{equation}
To summarize what we know so far: 
\begin{equation}\label{eq: case work on size of S(gamma,p)}
    |S(\gamma,p)| \ll_{n,d} \begin{cases}
        p^{n-1/2}, & \gamma = 0\in \F_p^n, \\ 
        \sum_{\substack{C\subset S_d \\ C \textrm{ has a 1-cycle}}} |S_C(\gamma,p)|, & \gamma\neq 0 \in \F_p^n.
    \end{cases}
\end{equation}

For $\gamma\neq 0$, we will individually bound each of these exponential sums using the stratification theorems of Katz and Laumon \cite{KatLau85} (further explained in Fouvry \cite{Fou00} and discussed in Fouvry-Katz \cite{FouKat01}), with one extra piece of information and the explicit dependency on $F$ recorded. 

\begin{thm}[Stratification for twisted Vieta varieties]\label{thm: stratification for twisted Vieta}
Let $F(Y,\bX)\in \Z[Y,\bX]$ be an absolutely irreducible polynomial of degree $d$ in $Y$ in $n+1$ variables. Let $C$ denote a conjugacy class in $S_d$ and define the family of exponential sums: 
\begin{equation}
    S_C(\gamma,p) = \sum_{(\bx,\alpha)\in \calV_{F,C}(\F_p)} e_p(\gamma\cdot \bx).
\end{equation}
Then there exists constants $C(F),N(F)>0$ and a stratification 
\begin{equation}
     \A^n_{\Z} = Y_0\supset Y_1 \supset \dots \supset Y_n
\end{equation}
such that $Y_i$ is a homogeneous subvariety of codimension $\geq i$, \textbf{independent of $C$}, and satisfies that for all $p\nmid N(F)$, $\gamma\in Y_{i}(\F_p)\setminus Y_{i+1}(\F_p)$, 
\begin{equation}
    |S_C(\gamma,p)| \leq C(F) p^{\frac{n+i}{2}}.
\end{equation}

Further, the following bounds holds: 
\begin{enumerate}
    \item $C(F) = O_{n,\deg F}(1),$
    \item $\log |N(F)| = O_{n,\deg F} \log \|F\|$,
    \item The degree of each $Y_i$ is bounded by $O_{n,\deg F}(1),$
    \item The number of irreducible componenets of $Y_i$ is $O_{n,\deg F}(1)$,
    \item The height of the strata $h(Y_i) = O_{n,\deg F}\log \|F\|$, i.e. one can write $Y_i$ as the zero set of polynomials $G_1,\dots,G_{s_i}$ with $\log\|G_{j}\|= O_{n,\deg F} \log \|F\|$ for each $j$.
\end{enumerate}
\end{thm}

\begin{remark}\label{rem: same strata}
    The fact that the strata are independent of $C$ should be expected from Proposition \ref{prop: existence of twisted variety} (3), as this property of the twisted Vieta varieties implies that all of the ``geometry'' of these varieties is equivalent. 
\end{remark}
\begin{proof}[Proof 1 of Theorem \ref{thm: stratification for twisted Vieta}]
     For a fixed conjugacy class, the existence of a stratification 
    \begin{equation}
        \A^n_\Z = Y_{0,C} \supset Y_{1,C}\supset \dots \supset Y_{n,C}
    \end{equation}
    (not independent of the conjugacy class $C$) with the desired properties follows immediately from the work of Katz and Laumon \cite{KatLau85} and the later work of Fouvry and Katz \cite{FouKat01} to conclude that $Y_{i,C}$ are homogeneous; indeed $\eta_C: \calV_{F,C} \rightarrow \A^n$ is a finite morphism. To see that $Y_{i,C}$ will be homogeneous, it suffices to make the observation that these strata $Y_{i,C}$ will be independent of the choice of additive character (we make the choice above as $e_p(x) = e(x/p)$, but we could replace it with $x\mapsto e(ax/p)$), hence by the arguments of \cite[p.131]{FouKat01} we can replace an initial stratum with a homogeneous subvariety of the stratum defined by the vanishing set of the homogeneous components of the generating set of the initial stratum. 

    We present the first construction. Define: 
    \begin{equation}
        Y_i = \cup_{C} Y_{i,C},
    \end{equation}
    that is $Y_i$ is the union across all conjugacy classes of $Y_{i,C}$. Take $N(F) = \prod_{C} N_{F,C}$ and $C(F) = \max_C |C_{F,C}|$. Then surely the bound 
    \begin{equation}
        |S_C(\gamma,p)|\leq C(F) p^{\frac{n+i}{2}}
    \end{equation}
    holds for any conjugacy class $C$ and $p\nmid N(F)$ and $\gamma\in Y_i(\F_p)\setminus Y_{i+1}(\F_p).$ 

    It remains to show the quantitative bounds (1)-(5) for this choice of strata. By our construction, it suffices to show that (1)-(5) holds for each conjugacy class $C$ and its respective strata $\{Y_{i,C}\}$ Indeed, applying \cite[Theorem 1.14]{BKW25x} produces for each conjugacy class $C$ strata $Y_{i,C}$ that satisfy (1)-(5) for all polynomials $F$ outside of a codimension one set (that may depend on $C$) within the moduli space of polynomials. Applying this procedure iteratively, as in \cite[Theorem 2.3]{BKW25x}, completes the proof. 
\end{proof}
While the above construction is simple for proving the theorem above, as discussed in Remark \ref{rem: same strata}, we can prove that taking the union is unnecessary.

\begin{proof}[Proof 2 of Theorem \ref{thm: stratification for twisted Vieta}]
    Again, for a fixed conjugacy class, the existence of a stratification 
    \begin{equation}
        \A^n_\Z = Y_{0,C} \supset Y_{1,C}\supset \dots \supset Y_{n,C}
    \end{equation}
    (not independent of the conjugacy class $C$) with the desired properties follows immediately from the work of Katz and Laumon \cite{KatLau85} and of Fouvry and Katz \cite{FouKat01}.

    Further, we can take our strata $\{Y_{i,C}\}$ to be independent of $C$.
    To begin, let $\ell$ be an auxiliary prime such that $\ell$ does not divide $\disc(F(Y,\bX))$. Define $K\in D_c^{\flat}(\A^n, \overline{\Q}_\ell)$ as 
    \begin{equation}
        K = R\eta_{C,!}\overline{\Q}_\ell[n](n/2).
    \end{equation}
    Observe that since $\eta_{C}$ is independent of $C$ when considered over the algebraic closure, we can immediately observe that we will be able to construct a stratification independent of $C$ to which $K$ is adapted. Nevertheless, let us give the concrete construction.

    As $\eta_C$ satisfies that all of its fibers over $\bx\in \A^n$ are finite, our object $K$ will be semiperverse and mixed of weights $\leq 0.$
    Let $\mathscr{W}$ be a stratification of $\A^n$ adapted to $K$. Our first claim is that we can choose $\mathscr{W}$ that is independent of $C$. In particular, $K$ is adapted to the following stratification of $\A^n$.
    For any partition $r_1+\dots + r_s = d$, we define 
    \begin{equation}
        W_{r_1,\dots,r_s} = \left\{\bx\in \A^n: \begin{array}{c}
             F(y,\bx) \textrm{ has roots $\alpha_1,\dots,\alpha_s$ (not necessarily distinct) in $\overline{\Q}$} \\
             \textrm{with multiplicity $r_1,\dots,r_s$ respectively}
        \end{array}\right\}.
    \end{equation}
    Then $K$ is adapted to the stratification of $\A^n$ given by
    \begin{equation}
        \emptyset = W_0 \supset W_1 \supset \dots \supset W_n = \A^n, 
    \end{equation}
    where we take 
    \begin{equation}
        W_i = \overline{\bigcup_{\dim(W_{r_1,\dots,r_s})\leq i} W_{r_1,\dots,r_s}}.
    \end{equation}
    Indeed, this stratification $\mathscr{W}$ is independent of the conjugacy class $C$ chosen. 

    Next, applying \cite[Theorem 2.1]{FouKat01} with the initial data of $\mathscr{W}$ and $K$, we produce a strata $\mathscr{Y}_C = \{Y_{i,C}\}$ and constants $c'(F,C),N'(F,C)>0$ to which $\textrm{FT}_\psi(K)$ is adapted to. Take 
    \begin{equation}
        N(F) = \prod_{C\subset S_d} N'(F,C), \quad c(F,C) = \max_{C\subset S_d} c'(F,C).
    \end{equation}
    These constants will now be independent of $C$ and the desired properties of the strata will still hold. Finally, the fact that $\mathscr{Y}_C = \{Y_{i,C}\}$ can be taken to be independent of $C$ follows from \cite[Theorem 4.1]{KatLau85}; this theorem implies that there exists some stratification $\mathscr{W}^\vee$ such that for any $K$ adapted to $\mathscr{W}$, the Fourier transform $\textrm{FT}_\psi(K)$ will be adapted to $\mathscr{W}^\vee$ -- from $\mathscr{W}^\vee$, we produce $\mathscr{Y}_C$ by applying the homogenization procedure described above. Since $\mathscr{W}$ is independent of $C$, so will $\mathscr{Y}_C$ be. 

    It remains to show how $C(F)$, $N(F)$, and $\{Y_i\}$ depend quantitatively on $\|F\|$. We follow the proof of \cite[Theorem 2.3]{BKW25x}. Let $M$ be the parameter space of polynomials $F(Y,\bX)\in \Z[Y,\bX]$ that are monic in $Y$ of degree $d$ and of total degree $\leq D$. Set $W=M\times \A_{\Z}^n$ and $\Delta:W\rightarrow M$ the canonical projection.
    \begin{equation}
        \Tilde{W} = \left\{(F,\bx, \bz)\in W\times \A_{\Z}^d: \begin{array}{c}
             F(Y,\bX) = Y^d + a_{d-1}(\bx) Y^{d-1}+\dots+a_0(\bx),\\
             z_1+\dots+z_d = -a_{d-1}(\bx),\\ 
             \vdots \\
             z_1\dots z_d = (-1)^d a_0(\bx).
        \end{array} \right\}
    \end{equation}
    Let $\pi:\Tilde{W}\rightarrow W$ be a projection from the subscheme. Note that $\pi$ is quasi-finite since the fibers of each $\bx\in \A^n$ is finite (i.e. there are finitely many solutions $\bz$ such that $z_1,\dots,z_d$ are solutions to $F(Y,\bx)=0$). We now apply the same proof as in \cite[Theorem 2.3]{BKW25x}, that is we apply \cite[Theorem 1.14]{BKW25x} to achieve the desired quantitive bounds for all parameters $F$ outside of a codimension one subscheme. Then we iterate the procedure in the same manner as \cite[Theorem 1.16]{BKW25x}.
    
\end{proof}

Let us now call the stratification produced by Theorem \ref{thm: stratification for twisted Vieta} (for any $C$):
\begin{equation}\label{eq: stratification notation}
    \A_\Z^n = Y_0 \supset Y_1 \supset \dots \supset Y_n.
\end{equation}
Since $Y_n$ is homogeneous and of dimension $0$, it must be that $Y_n = \{\mathbf{0}\}$ -- in the case that $\gamma\in Y_n(\F_p)$, we have the separate bound for $|S(\gamma,p)|$ given by \eqref{eq: case work on size of S(gamma,p)}. Otherwise we have the following statement, for $p\nmid N(F)$ and $\gamma \neq 0\in \calU(\F_p)$, if have that $\gamma \in Y_{i}(\F_p)\setminus Y_{i+1}(\F_p)$, then 
\begin{equation}\label{eq: bound on exp sum from strata (sum over conjugacy)}
    |S(\gamma,p)| \leq \sum_{\substack{C\subset S_d \\ C\textrm{ has a 1-cycle}}} |S_C(\gamma,p)| \ll_{d,\deg F} p^{\frac{n+i}{2}}.  
\end{equation}

We can now proceed as in \cite[\S 6]{BPW25x}, as we have the identical bounds on the exponential sums, except for the second moment bounds of \cite[\S 5]{BPW25x}. We now take a detour to introduce some new notions. 

\section{Proof of Theorem \ref{thm: completely n allowable}}\label{sec: n-genuinely closed}

To outline the remaining parts of the proof, we first set up a variation of Noether's Lemma that will be applied in a later section. Then, we will prove the new second moment bound (Lemma \ref{lem: second moment bound}) which will replace \cite[Proposition 5.3]{BPW25x}. Finally, we collect our bounds together in \S5.3 to establish Theorem \ref{thm: completely n allowable}.

\subsection{Variation's of Noether's Lemma}\label{subsec: Noether lemma}

First, let us recall the original statement of Noether's Lemma, as presented in \cite[Ch. VI Thm. 2A]{Sch76}. 

\begin{lemma}[{\cite[Ch. VI Thm. 2A]{Sch76}}]
There exist forms $g_1,\dots,g_s$ in variables $A_{i_1,\dots,i_n}$ with $i_1+\dots+i_n\leq d$ such that the polynomial 
\begin{equation}
    f(X_1,\dots,X_n) = \sum_{i_1+\dots+i_n\leq d} a_{i_1,\dots,i_n} X_1^{i_1}\dots X_n^{i_n}
\end{equation}
is reducible over $\overline{k}$ or of degree $<d$ if and only if 
\begin{equation}
    g_j(\{a_{i_1,\dots,i_n}\})=0, \quad 1\leq j\leq s.
\end{equation}
Moreover, these forms depend only on $n$ and $d$, and are independent of the field $k$ in the sense that if $\text{char}(k)=0$, they are fixed forms with rational integer coefficients; while if $\text{char}(k)=p>0$, they are obtained by reducing the integral coefficients modulo $p$. 
    
\end{lemma}

In the proof of Lemma \ref{lem: second moment bound}, we want a more involved version of the lemma above that detects for which vectors $\bz\in \Z^{n-1}$, the number of geometrically irreducible components of our Vieta varieties $\calV_{F(Y,X,\bz)}$ changes. 
\begin{lemma}\label{lem:Noether_lemma}
    Let $ F(Y, X, \bZ) \in \Z[Y, X, \bZ]$ be an absolutely irreducible polynomial monic in $Y$. There exists a set of polynomials $g_1(\bZ), \dots, g_{m}(\bZ) \in \Z[\bZ]$ (potentially $0$) such that for all algebraically closed fields $\bar{k}$ and $\bz \in \bar{k}^{n-1}$ the number of geometrically irreducible components of $(\mathcal{V}_{F(Y, X, \bz)})_{\bar{k}}$ is equal to the number of geometrically irreducible components of $(\mathcal{V}_{F(Y, X, \bZ)})_{\bar{k}}$ if and only if $g_i(\bz) \neq 0 $ for some $1 \leq i \leq m$.

    We may choose $g_1, \dots, g_m$ such that $m = O_{n,\deg F}(1)$ and for all $1 \leq i \leq m$ we have $\log ||g_i|| \ll_{n, \deg F} \log (||F|| + 3)$.

    Moreover, if $\bar{k} = \bar{\F}_p$, $\bz \in \F_p^{n - 1}$ and $g_i(\bz) \neq 0$ for some $i$ then then the set of irreducible components of $(\mathcal{V}_{F(Y, X, \bz)})_{\bar{\F}_p}$ and $(\mathcal{V}_{F(Y, X, \bZ)})_{\bar{\F}_p}$ are isomorphic as sets equipped with an action of $S_d$ and Frobenius.
\end{lemma}
\begin{proof}
    The number of geometric fibers of a finite \'etale map is locally constant so the number of geometrically irreducible components of $(\mathcal{V}_{F(Y, X, \bz)})_{\bar{k}}$ will only depend on which stratum of $\overline{\F}_p^n = \bigsqcup_{i=0}^k \calY_i(\bar{k})$ from Proposition \ref{prop:components_Vieta_varieties_families} contains the vector $\bz$. Let $I$ denote the set of strata and for each $\mathcal{Y}_i \in I$ let $n_{\mathcal{Y}_i}$ be the the number of geometrically irreducible components of $(\mathcal{V}_{F(Y, X, \bz)})_{\bar{k}}$ for $\bz \in \calY_i$.

    We claim that if $\mathcal{Y}_i, \mathcal{Y}_j \in I$ are such that $\mathcal{Y}_i \subset \overline{\mathcal{Y}_j}$ then $n_{\mathcal{Y}_i} \geq n_{\mathcal{Y}_j}$. To prove the claim we proceed as follows. Let $\overline{\bz_i}, \overline{\bz_j}$ be geometric points lying over the irreducible components of $\mathcal{Y}_i, \mathcal{Y}_j$ respectively. Recall the \'etale sheaf $\mathcal{F} :=\mathrm{Irr}(\mathcal{V}_F^{\mathrm{sm}} /\A^n_F)$ equipped with its natural $S_d$-action from the proof of Lemma \ref{lem:components_Vieta_variety}. The stalk $\mathcal{F}_{\overline{\bz_i}}, \mathcal{F}_{\overline{\bz_j}}$ are by definition the sets of irreducible components over $\bz_i, \bz_j$ respectively. They are thus transitive $S_d$-sets of size $n_{\mathcal{Y}_i}, n_{\mathcal{Y}_j}$ respeectively. 

    The assumption that $\mathcal{Y}_i \subset \overline{\mathcal{Y}_j}$ means that the \'etale sheaf $\mathcal{F}$ induces an $S_d$-equivariant specialization map $\mathcal{F}_{\overline{\bz_j}} \to \mathcal{F}_{\overline{\bz_i}}$, see \cite[\href{https://stacks.math.columbia.edu/tag/0GJ2}{Tag 0GJ2}]{stacks-project} for the construction. As these $S_d$-sets are transitive this implies that $n_{\mathcal{Y}_i} \leq n_{\mathcal{Y}_j}$.

    Let $M$ be the number of geometrically irreducible components of $(\mathcal{V}_{F(Y, X, \bZ)})_{\overline{\Q}}$. Consider now the collection of strata $J := \{\mathcal{Y}_i \in I: n_{\mathcal{Y}_i} < M\}$. This collection of strata is closed under closure by the claim, so $\bigcup_{\mathcal{Y}_i \in J} \mathcal{Y}_i \subset \A^n_{\Z}$ is a closed subscheme. We may then take $g_1(\bZ), \dots, g_{m}(\bZ) \in \Z[\bZ]$ to be any set of generators of the ideal defining this subscheme.

    For the upper bounds we consider the universal family of polynomials of in $n+1$ variables, monic in $Y$, and of degree $\leq D$; let $\bT$ be the variable for the coefficients in this universal family.     
    In particular, define \begin{equation}
        P(Y,X,\bZ,\bT) = \sum_{i_0,\dots,i_n} T_{i_0,\dots,i_n} Y^{i_0}X_1^{i_1}\dots X_n^{i_n}.
    \end{equation} Let $\bt$ be such that $F(Y, X, \bZ) = P(Y, X, \bZ, \bt)$. We repeat the same argument for $\calV_{P(Y,X,\bZ,\bT)}$ and create a stratification $I_P$. Then set $J_P:= \{\calY_{i,P}\in I_P: n_{\calY_{i,P}}<M\}$ to be a collection of strata (recall that $M$ is the number of geometrically irreducible components of $\calV_{F(Y,X,\bZ)}$). Again, since $\cup_{\calY_{i,P}\in J_P} \calY_{i,P}$ is a closed subscheme, we find polynomials $g_i(\bZ, \bT) \in \Z[\bZ, \bT]$ such that $g_i(\bZ) = g_i(\bZ, \bt)$. The polynomials $g_i(\bZ, \bT)$ only depend $n$, $D$ and $M = O_D(1)$ so the upper bounds follow.
    
    For the last claim, note that if such a $\bz$ exists then $\bigcup_{\mathcal{Y}_i \in J} (\mathcal{Y}_i)_{\F_p} \subsetneq \A^n_{\F_p}$ so then $(\mathcal{V}_{F(Y, X, \bZ)})_{\overline{\Q}}$ has the same number of irreducible components as the geometric generic fiber of $(\mathcal{V}_{F(Y, X, \bZ)})_{\overline{\Q}} \to \A^{n - 1}_{\overline{\Q}}$. It follows that every component of $(\mathcal{V}_{F(Y, X, \bZ)})_{\overline{\Q}}$ is geometrically irreducible over $\overline{\Q}(\bZ)$.

    Let $\eta \in \A^{n-1}_{\Q}$ be the generic point and $\bar{\eta} \in \A^{n-1}_{\Q}$ a geometric point over it. The above implies that the $\Gal(\overline{\Q(\bZ)}/\Q(\bZ))$-action on $\mathcal{F}_{\bar{\eta}}$ factors through $\Gal(K/\Q)$, where $K/\Q$ is finite.

    Let $\bz \in \F_p^{n - 1}$ such that $g_i(\bz)\neq 0$ for some $i$ and $\bar{\bz}$ a geometric point lying over it. The specialization map $\mathcal{F}_{\bar{\eta}} \to \mathcal{F}_{\bar{\bz}}$ is an $S_d$-equivariant bijection by the construction of the $g_i$. But the specialization map is also functorial and thus Galois equivariant. In particular $p$ is unramified in $K$ and the Galois action on $\mathcal{F}_{\bar{\bz}}$ is compatible with the action of the Frobenius element $\Frob_p \in \Gal(K/\Q)$, it is in particular independent of the choice of $\bz$, which is what we had to show. 
\end{proof}

\begin{lemma}\label{lem:Noether_lemma_twisted}
    Let $ F(Y, X, \bZ) \in \Z[Y, X, \bZ]$ be an absolutely irreducible polynomial monic in $Y$. Let $g_1(\bZ), \dots, g_{m}(\bZ) \in \Z[\bZ]$ be the polynomials from Lemma \ref{lem:Noether_lemma}.

    Let $p$ be a prime and $C \subset S_d$ a conjugacy class. If $\bz \in \F_p^{n-1}$ and $g_i(\bz) \neq 0$ for some $i$ then the number of irreducible components of $(\mathcal{V}_{F(Y, X, \bZ), C})_{\bar{\F}_p}$ which are defined over $\F_p$ is equal to the number of irreducible components of $(\mathcal{V}_{F(Y, X, \bZ), C})_{\bar{\F}_p}$ defined over $\overline{\F}_p$.
\end{lemma}
\begin{proof}
    An irreducible component over $\bar{\F}_p$ is defined over $\F_p$ if and only if it is fixed by Frobenius, so this lemma follows from the last claim of Lemma \ref{lem:Noether_lemma} and \eqref{eq:sC(p) frobenian claim 1}.
\end{proof}

\subsection{Second moment bound}\label{subsec: second moment bound}
As aforementioned, the proof of Theorem \ref{thm: completely n allowable} matches identically to the proof of \cite[Theorem 6.4]{BPW25x}, with the exception of the second moment bound for the contribution of those strata containing linear irreducible components. For these, we need to replace \cite[Proposition 5.3]{BPW25x} with a corresponding bound for our new sieve weights.

\begin{lemma}\label{lem: second moment bound}
Let $F(Y,\bX)$ be an absolutely irreducible polynomial, monic in $Y$, and $\deg_Y F \geq 2$. Assume that $F(Y,\bX)$ is $n$-genuinely closed over $\overline{\Q}$. Then there exists a finite set of exceptional primes $\calE_F$ satisfying that $|\calE_F|\ll_{n,\deg F} \log \|F\|/ \log\log\|F\|$ such that for all $p\not\in \calE_F$,
\begin{equation}
    \sum_{\bu \in \{u_1=0\}\subset \F_p^n} |S(\bu,p)|^2 \ll_{n,\deg F} p^{2n-1}.
\end{equation}
\end{lemma}
\begin{proof}
    First, we expand the square: 
    \begin{multline}
        \sum_{\bu \in \{u_1=0\}} |S(\bu,p)|^2 = \sum_{\bx,\bx'\in \F_p^n} (\mathbf{1}_{\exists y: F(y,\bx)=0} -s(p)) (\mathbf{1}_{\exists y: F(y,\bx')=0}-s(p)) \sum_{\bu\in \{u_1=0\}} e_p(\bu\cdot (\bx-\bx')) \\
        =  p^{n-1} \sum_{\bz\in \F_p^{n-1}}\left|\sum_{x_1\in \F_p}( \mathbf{1}_{\exists y: F(y,x_1,\bz)=0} - s(p))\right|^2. 
    \end{multline}
    We claim that under our assumptions, for all primes not in $\calE_F$, for all but $O_{n,\deg F}(p^{n-2})$ values of $\bz\in \F_p^{n-1}$, we have that 
    \begin{equation}\label{eq: second moment claim for number of exceptional z}
        \left|\#\{x_1\in \F_p: \exists y, F(y,x_1,\bz)=0\} - s(p) p\right| \ll_{\deg F} p^{1/2}.
    \end{equation}
    It is straightforward to follow the proof of \cite[Proposition 5.3]{BPW25x} see that this bound is sufficient to prove the lemma. 

    To approach this claim, we first fix a value of $\bz$. Then by Proposition \ref{prop: decomposition of the weight}, 
    \begin{equation}
        \#\{x_1\in \F_p: \exists y, F(y,x_1,\bz)=0\} = \sum_{x_{1}\in\mathbb{F}_{p}}\sum_{\substack{C\subset S_d \\ C\textrm{ contains a 1-cycle}}} |\Aut(W_C)|^{-1} |\eta_C^{-1}((x_1,\bz))|.
    \end{equation}
    Further, we know that at all but finitely many primes, denoted as $\calE_F'$, 
    \begin{equation}
        s(p) = \sum_{\substack{C\subset S_d \\ C \textrm{ contains a 1-cycle}}} |\Aut(W_C)|^{-1} s_C(p). 
    \end{equation}
    Further $\calE_F'$ is given by those primes dividing $\disc(F(Y,\bX))$, and hence $|\calE_F'| \ll_{n,\deg F}\log \|F\|/\log\log \|F\| $.

    So, it suffices to show that for each conjugacy class $C\subset S_d$, for all primes $p\not\in \calE_F$, we have that for all but $O_{n,\deg F}(p^{n-2})$ values of $\bz\in \F_p^{n-1}$, 
    \begin{equation}
        |\#\{(x_1,\alpha)\in \F_p^2: (x_1,\bz,\alpha) \in \calV_{F,C}(\F_p)\} - s_C(p) p |\ll_{\deg F} p^{1/2}.
    \end{equation}

    Let $\pi:\calV_{F,C}\rightarrow \A^{n-1}$ be given by $(\bx,\alpha)\mapsto (x_2,\dots,x_n)$. 
    Since $s_C(p)=: s_C$ denotes the number of geometrically irreducible components of $\calV_{F,C}$ defined over $\F_p$, by the Lang-Weil bound, the above is equivalent to asking for which $\bz\in \A_{\F_p}^{n-1}$, $\pi^{-1}(\bz)$ has $s_C$ geometrically irreducible components as $\calV_{F,C}$ defined over $\F_p$.

    By Lemma \ref{lem:Noether_lemma} and Lemma \ref{lem:Noether_lemma_twisted}, there exists a set of forms  $g_{1}(\bZ), \dots, g_{m}(\bZ) \in \Z[\bZ]$ (independent of $C$) satisfying that if $g_{i}(\bz)\neq 0 \bmod p$ for some $i$, then $\pi^{-1}(\bz)$ has the same number of geometrically irreducible components as $\calV_{F,C}$, i.e. the number of geometrically irreducible components defined over $\F_p$ is $s_C.$ 
    
    Next, we claim that not all $g_{i}(\bZ) = 0 \in \Z[\bZ]$ as polynomials in $\bZ$. Since $g_1,\dots,g_m$ are independent of $C$, it suffices to consider the situation when $C=1$ and $\calV_{F,C} = \calV_{F}$, our (untwisted) Vieta variety which is globally defined over $\Q$. It is now that we will use the assumption that $F(Y,\bX)$ is $n$-genuinely closed. Let $U\subset \Q^{n-1}$ denote the open set from subtracting the closed sets where the coefficient polynomials of the defining polynomials for $\calV_{F}$ vanish (in particular, those for which the coefficient polynomials of $F(Y,X_1,\bz)$ vanish). Let $\Omega_F$ denote the splitting field of $F(Y,\bX)$ over $\Q(Y,\bX)$ and let $k = \overline{\Q}\cap \Omega_F$. Let $\Omega_{F,\bz}$ denote the splitting field of $F(Y,X_1,\bz)$ over $\Q(X_1)$. Let $U'\subset \Q^{n-1}$ denote the set of $\bz\in \Q^{n-1}$ where $\Gal(\Omega_{F,\bz}/k(X_1)) \cong \Gal(\Omega_F/k(\bX))$ (it is known that the set where $\Gal(\Omega_{F,\bz}/k(X_1))\subsetneq \Gal(\Omega_F/k(\bX))$ is a thin set, hence $U'$ is open and dense).

    Assume for contradiction that $g_{i}(\bZ)$ vanishes identically for all $i$ on $U\cap U'$. Then $\pi^{-1}(\bz)\subset \calV_F$ contains more than $s_1$ geometrically irreducible components defined over $\Q$ for all $\bz\in U\cap U'$; in other words, $[S_d: \Gal(\Omega_{F,\bz}/\overline{\Q}(X_1))] > [S_d:\Gal(\Omega_F/\overline{\Q}(\bX))] = [S_d:\Gal(\Omega_F/k(\bX))].$ On the other hand, by construction, since $\bz\in U\cap U'$, we know that $[S_d:\Gal(\Omega_F/k(\bX))]=[S_d:\Gal(\Omega_{F,\bz}/k(X_1))]$ and hence $k(X_1)\subsetneq \overline{\Q}(X_1).$. Hence, we know that for every $\bz\in U\cap U'$ there exists a nontrivial extension $L_{\bz}/k$ such that
    \begin{equation}
        k(X_1)\subsetneq L_{\bz}(X_1)\subset \Omega_{F,\bz}.
    \end{equation}
    In other words, $F(Y,X_1,\bz)$ is not $n$-genuinely closed over $k$ for every $\bz\in U\cap U'$

    On the other hand, we know that $F(Y,\bX)$ is $n$-genuinely closed over $\overline{\Q}$; by definition of $k = \overline{\Q}\cap \Omega_F$, we must have that $F(Y,\bX)$ is $n$-genuinely closed over $k$. We claim that there exists a dense open subset $V\subset \Q^{n-1}$ where for all $\bz\in V$, $F(Y,X_1,\bz)$ is $n$-genuinely closed over $k$. This would immediately give us our contradiction, since $U\cap U'\cap V \neq \emptyset.$ 

    It remains to prove the claim. Let $W= \Spec \mathcal{O}_{\Omega_F}$. Since $k[X_2,\dots,X_n]\hookrightarrow \mathcal{O}_{\Omega_F}$, we have a morphism:
    \begin{equation}
        f: W\rightarrow \A^{n-1}_k.
    \end{equation}
    Let $V'\subset \A^{n-1}_k$ denote the set of $u\in \A_{k}^{n-1}$ such that the fiber
    \begin{equation}
        f_u: W_u\rightarrow \A^{n-1}_{k(u)}
    \end{equation}
    is geometrically integral. For such $\bz\in V'$, we would know that $k(\bz) = k$ is integrally closed in $k(W_\bz) = \Omega_{F,\bz}$; hence by \cite[Theorem 4.1]{BPW25x_gen}, $\Omega_{F,\bz}$ will be a strongly $1$-genuine extension of $k(X_1)$ and hence $F(Y,X_1,\bz)$ is $n$-genuinely closed over $k$. Moreover, $V'$ contains the generic fiber and hence contains a nonempty open subset $V''\subset \mathbb{A}_{k}^{n-1}$. Let $V''^c\subset \mathbb{A}_{k}^{n-1}$ denote the complement of $V''$, which is Zariski closed and hence a proper subvariety. Then we have that 
    \begin{equation}
        V''^c(\Q^{n-1}) = \bigcap_{\sigma\in \Gal(k/\Q)} \sigma(V''^c)(\Q).
    \end{equation}
    Then let $V = V''( \Q^{n-1})$ be the complement of the above set; since $\sigma(V''^c)(\Q)$ is closed for each $\sigma$, we know that $V$ is open. Further, $V$ is nonempty: otherwise, one would have that $\mathbb{Q}^{n-1}\subset  V''^c(k)$, which would implied $V''^c=\mathbb{A}_{k}^{n-1}$, since $\mathbb{Q}^{n-1}$ is Zariski dense in $\mathbb{A}_{k}^{n-1}$, and $V''^c$ is closed, which would contradict the fact that $V''\subset\A_{k}^{n-1}$ is not empty.  \\ 

    Now that we have established that $g_{i}(\bZ)\in \Z[\bZ]$ is not identically zero for all $i$, we have that 
    \begin{equation}
        |\#\{(x_1,\alpha)\in \F_p^2: (x_1,\bz,\alpha)\in \calV_{F,C}(\F_p)\}-s_C(p)p| \ll_{n,\deg F} \begin{cases}
            p^{1/2}, & \exists i, g_{i}(\bz)\neq 0 \bmod p , \\
            p, & \text{otherwise}.
        \end{cases}
    \end{equation}
    Let $\calE_F$ now denote the set of primes where $g_{i}(\bz)$ is identically zero mod $p$ for all $i$. It is straightforward to see that $|\calE_F|\ll_{n,\deg F} \log \|F\|/\log\log \|F\|$.
    We know that for $p\not\in \calE_F$, $g_{i}(\bz)\in \F_p[\bz]$ are not $0$ for all $i$. Thus, we have the desired claim \eqref{eq: second moment claim for number of exceptional z} and this finishes the proof of the lemma.
        
\end{proof}

\begin{remark}
    Note that in the proof of Lemma \ref{lem: second moment bound}, we decompose $S(\bu,p)$ into the relevant conjugacy classes and bound the contribution from each individually. Thus, we achieve the same bound that apart from a finite set of exceptional primes $\calE_F$ with $|\calE_F|\ll \log\|F\|/\log\log \|F\|$
    \begin{equation}
        \sum_{\bu\in \{u_1=0\}\subset \F_p^n} \left|\sum_{\bx\in \F_p^n} w_{F,e}(p,\bx)e_p(\bu\cdot \bx)\right|^2 \ll_{n,\deg F} p^{2n-1}.
    \end{equation}
\end{remark}

\subsection{Application to counting integral points on thin sets of type II}
Let us now complete the proof of Theorem \ref{thm: completely n allowable}. With the new second moment bound in hand, and in addition to establishing our stratification for $S_C(\gamma,p)$ in Theorem \ref{thm: stratification for twisted Vieta}, we are now ready to follow \cite[\S6]{BPW25x} essentially word-for-word to establish our bound. We will be brief, and refer the reader to \cite[\S6]{BPW25x} for a more rigorous treatment. 

Recall that by Corollary \ref{cor: quantitative polynomial sieve}, we have that 
\begin{equation}
    N(F,B) \ll_F B^{n-1} + \frac{\log P}{P}\cdot B^n + \frac{(\log P)^2}{P^2} \sum_{p\neq q\in \calP} T(p,q;B),
\end{equation}
where we had defined $T(p,q;B)$ in \eqref{eq: def T(p,q;B)}. Let $\calE_F$ denote the set of exceptional primes that divide $N(F)$ from Theorem \ref{thm: stratification for twisted Vieta} as well as those that divide $\disc(F(Y,\bX))$. By \eqref{eq: stratification notation} and \eqref{eq: bound on exp sum from strata (sum over conjugacy)}, for $p,q\not\in \calE_F$, 
\begin{multline}
    T(p,q;B) \leq \frac{B^n}{(pq)^n} \sum_{\substack{\gamma \in \Z^n}} \prod_{i=1}^n \left(1+\frac{|\gamma_i|B}{pq}\right)^{-M} \left(\max_{1\leq i\leq n-1} p^{\frac{n+i}{2}} \mathbf{1}_{\gamma\in Y_i(\F_p)}  \right)\left(\max_{1\leq j\leq n-1} q^{\frac{n+j}{2}} \mathbf{1}_{\gamma\in Y_j(\F_q)}\right).
\end{multline}
Here we have subtly used that the strata $\{Y_i\}$ are homogeneous varieties; we have also inputted in the argument of \cite[\S6]{BPW25x} that allows us to sum up to the $(n-1)$th strata since at $Y_n=\{0\}$, at which we apply a separate bound for $|S(0,p)|=O_{n,\deg F}(p^{n-1/2}).$

We now follow \cite[\S6.8, 6.9]{BPW25x} line by line until we reach \cite[\S6.10]{BPW25x}, i.e. the degenerate case of the global/global contribution (when the strata is linear). 
We now use Lemma \ref{lem: second moment bound} in place of \cite[Proposition 5.3]{BPW25x}, now utilizing the assumption that $F(Y,L(\bX))$ is $n$-genuinely closed over $\overline{\Q}$ for all $L\in \GL_n(\Q)$ (which must cover the linear transformation corresponding to the degenerate component). Since Lemma \ref{lem: second moment bound} is of the same strength as \cite[Proposition 5.3]{BPW25x}, we proceed as in \cite[\S6.10]{BPW25x}. No changes are required from \cite[\S6.10, \S6.11]{BPW25x}, nor in \cite[\S7]{BPW25x}. 

We now conclude that with the choice of $P = B^{\frac{n}{n+1}},$ if $F(Y,L(\bX))$ is $n$-genuinely closed over $\overline{\Q}$ for all linear transformations $L\in \GL_n(\Q)$, then 
\begin{equation}
    N(F,B) \ll_{F,\epsilon} B^{n-1+\frac{1}{n+1}+\epsilon}.
\end{equation}
Further, we see that if $\Omega_F\cap \overline{\Q}=k$, then we have the stronger bound that for some $c>0$, 
\begin{equation}
    N(F,B) \ll_{k,n,\deg F,\epsilon} \log(\|F\|+2)^c B^{n-1+\frac{1}{n+1}+\epsilon}.
\end{equation}
This concludes the proof of Theorem \ref{thm: completely n allowable}.\qed

\begin{remark}
    By following the exact same proof with the weight function $w_{F,e}(p,\bx)$, we also obtain Theorem \ref{thm: d-factor}.
\end{remark}

\section{Examples of $n$-genuinely closed polynomials}\label{sec: examples and genericity}

\begin{example}[Strongly $n$-genuine but not $n$-genuinely closed extensions]

Consider the polynomial
\[
F(Y, X_1, X_2) := Y^3 - 3(X_1^2 + X_2)Y - 2X_1(X_1^2 + X_2).
\] 
The discriminant of this polynomial in $Y$ is
\[
\Delta_F = 4 \cdot 27 \cdot (X_1^2 + X_2)^3 -27 \cdot 4 \cdot X_1^2 \cdot (X_1^2 + X_2)^2 = 3 \cdot 6^2  \cdot X_2 \cdot (X_1^2 + X_2)^2.
\]
This is not a square in $\overline{\Q}[Y, X_1, X_2]$ so $F$ has Galois group $S_3$.
On the other hand, the quadratic resolvent of this extension is $\Q[\sqrt{\Delta_F}] = \Q[\sqrt{3X_2}]$ which is clearly not $n$-genuine so $F$ is not $n$-genuinely closed.

Let us now explain why this polynomial is strongly $n$-genuine. Cubic extensions have no proper non-trivial subextensions so it suffices to show that it is $n$-genuine. Assume that it is not. There thus exists a polynomial $G(Y, X_1,X_2) \in \Q[Y, Z]$, monic and cubic and irreducible in $Y$, such that $F(Y, X_1, X_2)$ and $G(Y, X_1,X_2)$ define the same field extension $K/\Q(X_1, X_2)$ and that $G(Y,X_1,X_2)$ is independent of either $X_1$ or $X_2$. The quadratic resolvent of $G(Y, X_1,X_2)$ thus has to define the same field as the quadratic resolvent of $F$, and thus $G(Y,X_1,X_2)= G(Y,X_2)$.

Now if $\Q[Y,X_1,X_2]/(G(Y,X_2))\cong \Q[Y,X_1,X_2]/(F(Y,X_1,X_2))$ then for any value of $x_2\in \Q,$ we would have that 
$\Q[Y,X_1]/(G(Y,x_2)) \cong \Q[Y,X_1]/(F(Y,X_1,x_2))$. Take $x_2$ such that $F(Y,X_1,x_2)$ is irreducible (by Hilbert irreducibility), then $\Q[Y,X_1]/F(Y,X_1,x_2)$ cannot be of the form $K(X_1)$ for some extension $K/\Q$. This gives us the desired contradiction and thus $F(Y,X_1,X_2)$ is strongly $2$-genuine.

\end{example}

\begin{example}[Cyclic polynomials]\label{ex: cyclic}
    We claim that if $F(Y,\bX) = Y^d - G(\bX)$ is a strongly $n$-genuine polynomial, then it is $n$-genuinely closed over $\overline{\Q}$. Consequently, if $F(Y,\bX)$ is strongly $(1,n)$-allowable then it is $(1,n)$-allowably $\overline{\Q}$-closed over $\Q$. 

    Note that $K := \overline{\Q}[Y, \bX]/(F(Y, \bX))$ is a Galois extension by Kummer theory, so it is equal to to its Galois closure and the claim holds by definition.
    
\end{example}

\begin{example}[Resolvent polynomials]

Let us consider a potential application of Theorem \ref{thm: completely n allowable} and a classical example of thin sets of type II. Let $f(z) = a_0 + a_1 z + \dots +a_n z^n$, then the set of coefficients $(a_0,\dots,a_n)\in \Q^{n-1}$ for which the Galois group of $f(z)$ is a strict subgroup of $S_n$ is given by a thin set of type II. This fact can easily be observed through the following explicit construction.

\begin{thm}[{\cite[Theorem 6.3.3]{Coh93}}]\label{thm: resolvent}
    Let $G\subset S_d$ be a subgroup. Let $H(X_1,\dots,X_d)$ be a polynomial satisfying that $$G = \{\sigma\in S_d: H(X_{\sigma(1)},\dots,H_{\sigma(d)}) = H(X_1,\dots,X_d)\},$$
    i.e. the stabilizer of $H(\bX)$ is $G$. Then define the resolvent polynomial $$R_{f,H}(Y) := \prod_{\sigma\in S_d/G} \left(Y-H(\theta_{\sigma(1)},\dots,\theta_{\sigma(d)})\right),$$
    where $\theta_1,\dots,\theta_n$ denote the roots of the polynomial $f(z)$ over $\overline{\Q}.$ Then $f(z)$ has Galois group contained in a conjugate of $G$ if and only if there is an integer solution to $R_{f,H}(Y) = 0$. 
\end{thm}

Further, Theorem \ref{thm: resolvent} allows us to consider families of polynomials. Consider the family: 
\begin{equation}
    a_0(\bX)+a_1(\bX)z+\dots +a_{d-1}(\bX) z^{d-1}+z^d \in \Z[\bX,z].
\end{equation}
Write the roots of the above polynomial as $\theta_1(\bX),\dots,\theta_d(\bX) \in \overline{\Q(\bX)}$.
Let $G\subset S_d$ be a subgroup and $H(X_1,\dots,X_d)$ be as in Theorem \ref{thm: resolvent} and define:
\begin{equation}
    R_{H}(Y,\bX) = \prod_{\sigma\in S_d/G} (Y-H(\theta_{\sigma(1)}(\bX),\dots,\theta_{\sigma(d)}(\bX)) = \sum_{i=0}^{[S_d:G]} b_i(\bX) Y^i.
\end{equation}
Since $R_{H}(Y,\bX)$ is symmetric in $\theta_1(\bX),\dots,\theta_{d}(\bX)$, the coefficient polynomials $b_i(\bX)$ will be functions in $a_0(\bX),\dots,a_{d-1}(\bX)$ (and hence in $\Z[\bX]$).
Thus,
\begin{multline}\label{eq: resolvent to be bounded}
    \#\{\bx\in \Z^n: \|\bx\|_\infty\leq B, \Gal(a_0(\bx)+a_1(\bx)z+\dots +a_{d-1}(\bx) z^{d-1}+z^d) \subset G\} \\
    \ll \#\{\bx\in \Z^n: \|\bx\|_\infty\leq B, \exists y\in \Z, R_{H}(y,\bx)=0\}.
\end{multline}

For $[S_d:G]>2$, these resolvent polynomials $R_{H}(Y,\bX)$ are a good source of non-cyclic polynomials for which upper bounds on \ref{eq: resolvent to be bounded} are of interest. Let us consider a specific polynomial family from here on. Assume that $A_0,\dots,A_{d-1}$ are $n\times n$ symmetric integral matrices and set 
\begin{equation}
    a_i(\bX) = \bX^T A_i \bX, \quad \forall i\in \{0,\dots,d-1\}.
\end{equation}
To apply Theorem \ref{thm: completely n allowable}, it suffices to find out when the corresponding polynomial $R_H(Y,\bX)$ is $(1,n)$-allowably $\overline{\Q}$-closed over $\Q$. Once this is shown, we can upper bound \eqref{eq: resolvent to be bounded} along this family of polynomials with coefficients varying in a \textit{quadratic} rather than linear way (in comparison with van der Waerden's conjecture \cite{ACDHKLOSS-vdW,Bhargava-vdW} where the coefficients are linear). 

\begin{lemma}
    Assume $d\geq 4$ is even and $n\geq 3$. If $\det(A_0)\neq 0$ and $A_0,\dots,A_{d-1}$ are simultaneously diagonalizable and linearly independent, then for proper subgroup $G\subset S_d$ and polynomial $H(X_1,\dots,X_d)$ as in Theorem \ref{thm: resolvent}, we have that $R_H(Y,\bX)$ is $(1,n)$-allowably $\overline{\Q}$-closed over $\Q$.
\end{lemma}
\begin{proof}
    First, we claim that the conditions are above guarantee that the Galois group of $a_0(\bX) + \dots + a_{d-1}(\bX)z^{d-1}+z^d$ over $\overline{\Q}(\bX)$ is $S_d$. 
    Since $A_0,\dots,A_{d-1}$ are simultaneously diagonalizable, we can assume that they are diagonal forms: 
    \begin{equation}
        a_i(\bX) = \sum_{j=1}^n c_{i,j} X_j^2.
    \end{equation}
    Further, we know that $(c_{0,1},\dots,c_{0,n}),\dots,(c_{d-1,1},\dots,c_{d-1,n})$ are linearly independent over $\overline{\Q}$. 
    
    Consider the Galois group $G_{\textbf{A}}$ over $\overline{\Q}(\bX)$ of 
    \begin{equation}
        z^{d} + z^{d-1} \left(\sum_{j=1}^n c_{d-1,j}X_j^2\right) + \left(\sum_{j=1}^n c_{0,j} X_j^2\right). 
    \end{equation}
    We claim that it is $S_d$. First, let $T_j = X_j^2$ for each $j$. Then consider the Galois group of the above polynomial over $\overline{\Q}(T_1,\dots,T_n)$; in this case since $(c_{0,1},\dots,c_{0,n}),\dots,(c_{d-1,1},\dots,c_{d-1,n})$ are linearly independent, this must be isomorphic to the Galois group of a generic degree $d$ monic polynomial, i.e. $S_d$. Then since $\overline{\Q}(\bX) = \overline{\Q}(T_1,\dots,T_n)(\sqrt{T_1},\dots,\sqrt{T_n})$ is a Galois extension, we have that 
    \begin{equation}
        G_{\textbf{A}}\subset S_d
    \end{equation}
    is a normal subgroup. 

    Let $\Delta(\bT)$ be the discriminant polynomial of $$z^{d} + z^{d-1} \left(\sum_{j=1}^n c_{d-1,j}T_j\right) + \left(\sum_{j=1}^n c_{0,j} T_j\right).$$  To show that $G_{\mathbf{A}} =S_d$, it suffices to show that $\sqrt{\Delta(\bT})\not\in \overline{\Q}(T_1,\dots,T_n)(\sqrt{T_1},\dots,\sqrt{T_n})$, as then $G_{\mathbf{A}}$ is a normal subgroup of $S_d$ containing a transposition. Consider 
    \begin{equation}
        \Delta(\bT) = \alpha \left(\sum_{j=1}^n c_{0,j} T_j\right)^{d-1} + \dots ,
    \end{equation}
    for some $\alpha\in \overline{\Q}$ and the remaining terms all of higher degree in $\bT$. Since $d$ is even, if $\Delta(\bT)$ is a square then we need that $c_{0,j}=0$ for all but one value of $j$; in other words, we require that $\sum_{j=1}^n c_{0,j}T_j = \beta T_k$ for some $k\in \{1,\dots,n\}$ and $\beta\in \overline{\Q}$. This, however, is ruled out by the assumption that $\det(A_0)\neq 0$. Thus, $\sqrt{\Delta(\bT})\not\in \overline{\Q}(T_1,\dots,T_n)(\sqrt{T_1},\dots,\sqrt{T_n})$ and $G_{\mathbf{A}} = S_d$ as desired. \\

    Next, we show that if $E$ is the splitting field of $a_0(\bX) + \dots + a_{d-1}(\bX)z^{d-1}+z^d$ over $\overline{\Q}(\bX)$, then $E$ is $n$-genuinely closed over $\overline{\Q}$. Since the conditions that $\det(A_0)\neq 0$ and $A_0,\dots,A_{d-1}$ are simultaneously diagonalizable and linearly independent are themselves independent under linear transformation by $\sigma\in \GL_n(\Q)$, this will be sufficient to then establish that for any $\sigma\in \GL_n(\Q)$, the splitting field of 
    $$a_0(\sigma(\bX)) + \dots + a_{d-1}(\sigma(\bX))z^{d-1}+z^d$$
    is $n$-genuinely closed over $\overline{\Q}$. Then, since the extension given by the splitting field of $R_H(Y,\bX)$ will be a subextension of $E$, $R_H(Y,\bX)$ will therefore be $(1,n)$-allowably $\overline{\Q}$-closed over $\Q$.

    Consider again the discriminant polynomial: $\Delta(\bX) = \disc(a_0(\bX) + \dots + a_{d-1}(\bX)z^{d-1}+z^d)$. Again, we have that for some $\alpha'\in \Q$ that
    \begin{equation}
        \Delta(\bX) = \alpha' (a_0(\bX))^{d-1} + \dots 
    \end{equation}
    where the remaining terms are of higher degree in $\bX$. Then let $g(\bX)$ be the squarefree part of $\Delta(\bX)$. Then observe that since $d$ is even and $\det(A_0)\neq 0$, $g(\bX)$ must satisfy that $\deg_{X_i}(g(\bX))\geq 1$ for each $i$. Therefore, $\overline{\Q}(\bX)(\sqrt{\Delta(\bX)})$ is $n$-genuine over $\overline{\Q}$.

    Now assume for contradiction that there exists $\overline{\Q}(\bX) \subsetneq M \subset E$ such that $M$ is not $n$-genuine. Assume WLOG that $M$ is independent of $X_1$, i.e. $M = M'(X_1)$ for an extension $M'/\overline{\Q}(X_2,\dots,X_n)$. Then let $\Omega'$ denote the Galois closure of $M'$. We know that 
    \begin{equation}
        \overline{\Q}(\bX)\subsetneq \Omega'(X_1)\subset E.
    \end{equation}
    Further, we know that $\Gal(E/\Omega'(X_1))$ is a proper normal subgroup of $S_d$. Since $d\geq 4$, $\Gal(E/\Omega'(X_1))\subset A_d$. Since $\overline{\Q}(\bX)(\sqrt{\Delta(\bX)})$ is the unique quadratic extension in $E$, we must have that $\Omega'(X_1)$ is an extension of $\overline{\Q}(\bX)(\sqrt{\Delta(\bX)})$, and therefore
    \begin{equation}
        \sqrt{\Delta(\bX)} \in M'(X_1).
    \end{equation}
    However, this is contradiction, since we have already seen that the squarefree part of $\Delta(\bX)$ depends nontrivially on $X_1$. Thus, we must have that $E$ is $n$-genuinely closed over $\overline{\Q}$. 
    
\end{proof}

\begin{corollary}
    Assume $d\geq 4$ is even and $n\geq d$. Let
    \begin{equation}
        f_\bX(z) := z^d + X_{d-1}^2 z^{d-1} + X_{d-2}^2 z^{d-2} + \dots + X_{1}^2 z + \left(X_1^2 + \dots + X_n^2 \right).
    \end{equation}
    Then 
    \begin{equation}
        \#\{\bx\in \Z^n: \|\bx\|_\infty\leq B, \Gal(f_\bX(z)) \subsetneq S_d\} \ll_\epsilon B^{n-1+\frac{1}{n+1}+\epsilon}.
    \end{equation}
\end{corollary}
\begin{proof}
    We see that $A_0 = I_n$ and $A_i = (\delta_{i,jk})$ where $\delta_{i,jk} = \mathbf{1}_{j=k=1}$. Therefore $\det(A_0)\neq 0$ and we have that $A_0,\dots,A_{d-1}$ are all linearly independent. So for any $G\subsetneq S_d$, the resolvent polynomial will be $(1,n)$-allowably $\overline{\Q}$-closed over $\Q$ and therefore we can apply Theorem \ref{thm: completely n allowable}.
\end{proof}

\end{example}

\subsection{Genericity}

\begin{thm}[Genericity]\label{thm: genericity}
Let $\calM_n(d_0,d_1,\dots,d_n)$ be the space of monic polynomials satisfying that $\deg_Y F \leq d_0$ and $\deg_{X_i} F\leq d_i$ for each $i\in \{1,\dots,n\}$. Then there exists a finite collection of polynomials $h_1,\dots,h_s$ in the coefficients of $F\in \calM_n(d_0,d_1,\dots,d_n)$ such that if $F$ is not $(1,n)$-allowably $\bar{\Q}$ closed over $\Q$, then $h_1(F) = \dots = h_s(F)=0$. 

Further, $h_1,\dots,h_s$ are not all identically zero and if $\calM\subset \calM_n(d_0,d_1,\dots,d_n)$ is a closed irreducible subset and there exists $P\in \calM$ such that $P$ is $(1,n)$-allowably $\bar{\Q}$-closed over $\Q$, then $(1,n)$-allowably $\bar{\Q}$-closed polynomials over $\Q$ are generic in $\calM$. 
\end{thm}

 \begin{corollary}\label{cor: genericity singularities}
For integers $d_0,\dots,d_n$, denote
\[
\mathcal{S}_n(d_0,d_1,\dots,d_n)=\{P\in\calM_n(d_0,d_1,\dots,d_n)\text{: }P\text{ is singular}  \}.
\]
Then $(1,n)$-allowably $\bar{\Q}$-closed polynomials over $\Q$ are generic in $\mathcal{S}_n(d_0,d_1,\dots,d_n)$.
\end{corollary} 
\begin{proof}
    We already have seen in Example \ref{ex: cyclic} that there are cyclic strongly $(1,n)$-allowable polynomials that are singular, and hence are $(1,n)$-allowably $\bar{\Q}$-closed over $\Q$. Take such a polynomial as our polynomial $P\in \mathcal{S}_n(d_0,\dots,d_n)$ and apply Theorem \ref{thm: genericity}.
\end{proof}

\begin{proof}[Proof of Theorem \ref{thm: genericity}]
    Consider $F(Y,\bX) \in \calM_n(D,k_1,...,k_n)$.
 Assume that $F(Y,\bX)$ is not $(1,n)$-allowably $\bar{\Q}$-closed over $\Q$. Then there is some linear transformation $\sigma\in \GL_n(\Q)$ such that the splitting field of $F_\sigma(Y,\bX)$, $\Omega_{F_\sigma}$, is not $n$-genuinely closed. That is, there is some set of indices $I\subsetneq \{1,\dots,n\}$ and a polynomial $G(Y,\bX_I)$ such that 
 \begin{equation}
     \bar{\Q}(\bX)\subsetneq N:= \bar{\Q}(\bX)[Y]/G(Y,\bX_I) \subset \Omega_{F_\sigma}.  
 \end{equation}
Without loss of generality, assume that $1\not\in I$ and hence $G$ is independent of $X_1$.

Recall that the number of geometrically irreducible components of $\calV_{F_\sigma}$ is given by $[S_d: \Gal(\Omega_{F_\sigma}/\bar{\Q}(\bX))]$. Since $\bar{\Q}(\bX)\subsetneq N$, we have that $[S_d:\Gal(\Omega_{F_\sigma}/\bar{\Q}(\bX)]\geq 2$ and therefore $\calV_{F_\sigma}$ has at least two geometrically irreducible components. 

Decompose $F_{\sigma}(Y,\bX)$ as 
\begin{equation}
    F_{\sigma}(Y,\bX) = \sum_{j,k} f_{1,j,k}(X_2,\dots,X_n;\sigma) Y^j X_1^k.
\end{equation}
We claim there exist polynomials $G_{1,F}(\sigma),\dots,G_{K,F}(\sigma)$ with coefficients depending polynomially on the coefficients of $F(Y,\bX)$ such that $G_{i,F}(\sigma)=0$ for each $i.$

To see this, we consider the family of polynomials $$F(Y,X_1;\mathbf{A},X_2,\dots,X_n) = \sum_{j,k} A_{j,k}(X_2,\dots,X_n;\sigma)Y^j X_1^k$$
where $A_{j,k}$ are share the same total degree as $f_{1,j,k}$ but the coefficients $\mathbf{A}$ are treated as variables. Since $\deg_Y F_\sigma = d$, we know that $\Gal(\Omega_{F(Y,X_1;\mathbf{A},X_2,\dots,X_n)}/\bar{\Q}(\bX,\mathbf{A})) = S_d$. Therefore, by Lemma \ref{lem:Noether_lemma}, we have polynomials $g_{i}(\mathbf{A},X_2,\dots,X_n)$ for $i\in \{1,\dots,m\}$ such that if $\Gal(\Omega_{F(Y,X_1;\ba,x_2,\dots,x_n)}/\bar{\Q}(X_1)) \subsetneq 
S_d$, we have that $g_{i}(\mathbf{A},X_2,\dots,X_n)=0$ for all $i$. Let $\ba_{F_\sigma}$ be the specialization such that 
\begin{equation}
    F(Y,X_1;\ba_{F_\sigma},X_2,\dots,X_n) = F_{\sigma}(Y,\bX).
\end{equation}
Then since $[S_d:\Gal(\Omega_{F_\sigma}/\bar{\Q}(\bX)]\geq 2$, we know that for every choice of $x_2,\dots,x_n$, we must have that $[S_d: \Gal(\Omega_{F(Y,X_1;\ba_{F_\sigma},x_2,\dots,x_n)}/\bar{\Q}(X_1))]\geq 2.$ Hence, for each $i\in \{1,\dots,m\}$, we have that 
\begin{equation}
    g_i(\ba_{F_\sigma},x_2,\dots,x_n)=0. 
\end{equation}
Therefore, as a polynomial in $\Z[X_2,\dots,X_n]$, 
\begin{equation}
    \forall i\in \{1,\dots,m\}, \quad g_i(\ba_{F_\sigma},X_2,\dots,X_n)=0. 
\end{equation}
Now, $\ba_{F_\sigma}$ depends polynomially on the entries of $\sigma$ and the coefficients of $F(Y,\bX)$, so this produces a system of polynomial $G_{1,F}(\sigma),\dots,G_{K,F}(\sigma)$ as desired. 

Finally, by \cite[Chapter V Thm. 1A]{Sch76}, there is a resultant system of forms $\tilde{h}_1,\dots,\tilde{h}_s$ in the coefficients of $g_{1,F},\dots,g_{K,F}$ such that there is a solution $\sigma$ if and only if $\tilde{h}_1=\dots=\tilde{h}_s=0$. Since the coefficients of $g_{1,F},\dots,g_{K,F}$ are themselves polynomials in the coefficients of $F(Y,\bX)$, this produces polynomials $h_1,\dots,h_s$ such that if $F(Y,\bX)$ is not $(1,n)$-allowably $\bar{\Q}$-closed over $\Q$, then 
\begin{equation}
    h_1(F) = \dots = h_s(F) = 0.
\end{equation}
By Example \ref{ex: cyclic}, there are examples of $(1,n)$-allowably $\bar{\Q}$-closed over $\Q$ polynomials and therefore $h_1,\dots,h_s$ cannot be identically zero. Similarly, if we assume that there exists $P\in \calM$ such that $P$ is $(1,n)$-allowably $\bar{\Q}$-closed over $\Q$, and therefore $h_1,\dots,h_s$ cannot be identically zero on $\calM$.

\end{proof}

\section*{Acknowledgments}
The authors would like to thank the organizers of the CRM thematic program ``Universal Statistics in Number Theory'' in Montreal where part of the project was conducted. The authors would also like to thank Lillian B. Pierce for comments on the project. The authors also are grateful to Igor Shparlinski for suggesting the problem of looking at degree $e$ factors of polynomials, for observing Remark \ref{rem: HIT}, and for helpful comments on a draft.

The second author was supported by the Herchel-Smith fund. The third author is supported by the NSF under grant. no DMS-2502864. Any opinions, findings, and conclusions or recommendations expressed in this material are those of the author and do not necessarily reflect the views of the National Science Foundation.

\section*{AI disclosure}
In this manuscript, the authors used artificial intelligence tools for exactly the following tasks:
\begin{itemize}
    \item Proofreading report done by ChatGPT Sol 5.6.
    \item The counterexample in Example 6.1 was produced by ChatGPT Sol 5.6 in a proofreading report of a previous version of the draft. 
    \item In Lemma 6.5, the criteria for the matrices $A_0,\dots,A_{d-1}$ for $R_H(Y,\bX)$ to be $(1,n)$-allowably closed was computed by GPT-6 Astra and provided along with a proof. The proof in Lemma 6.5 was human-written, but was heavily influenced by the proof provided by GPT-6 Astra.
\end{itemize}

\bibliographystyle{plain}
\bibliography{biblio}

\end{document}